\documentclass[11pt,a4paper,reqno]{amsart}

\usepackage[T1]{fontenc}
\usepackage{lmodern}
\usepackage{microtype}
\usepackage[margin=3cm]{geometry}

\usepackage{amssymb}
\usepackage{mathtools}
\usepackage{xcolor}
\usepackage{enumerate}
\usepackage{hyperref}

\definecolor{ExternalLinkBlue}{HTML}{17365D}
\definecolor{InternalLinkBlue}{HTML}{1375CB}
\definecolor{CitationGreen}{HTML}{00873F}
\hypersetup{
    colorlinks=true,
    urlcolor=ExternalLinkBlue,
    filecolor=ExternalLinkBlue,
    linkcolor=InternalLinkBlue,
    citecolor=CitationGreen
}

\theoremstyle{plain}
\newtheorem{theorem}{Theorem}[section]
\newtheorem{lemma}[theorem]{Lemma}
\newtheorem{proposition}[theorem]{Proposition}
\newtheorem{corollary}[theorem]{Corollary}

\theoremstyle{definition}
\newtheorem{definition}[theorem]{Definition}

\newtheorem*{question*}{Question}

\theoremstyle{remark}
\newtheorem{remark}[theorem]{Remark}

\numberwithin{equation}{section}

\newcommand{\R}{\mathbb{R}}
\newcommand{\C}{\mathbb{C}}

\title[Bi-H\"older maps and complex interpolation]{Bi-H\"older maps between spheres of Banach spaces via complex interpolation of families}

\author[Fantato]{Giulia~Fantato}
\address{Departamento de Matem\'atica, IME, Universidade de S\~ao Paulo, S\~ao Paulo, Brazil}
\email{giulia.fantato@ime.usp.br}

\author[Ferenczi]{Valentin~Ferenczi}
\address{Departamento de Matem\'atica, IME, Universidade de S\~ao Paulo, S\~ao Paulo, Brazil}
\email{ferenczi@ime.usp.br}


\thanks{G.~Fantato was supported by the S\~ao Paulo Research Foundation
(FAPESP), grant 2023/07557-2. V.~Ferenczi was supported by FAPESP,
grant 2023/12916-1, and by CNPq, grant 304194/2023-9.}

\date{}

\begin{document}

\begin{abstract}
We study maps between unit spheres of Banach spaces arising from complex
interpolation of families, obtaining bounds for the moduli of continuity
of these maps in terms of the moduli of convexity and smoothness of
the interpolation spaces. By extending the interpolation family by
antiduality, we show that the sphere of every arcwise
$\theta$-Euclidean space is bi-H\"older homeomorphic to that of $\ell_2^n$,
with exponents $1/(2-\theta)$ and $\theta$ for the map and its inverse,
respectively, and constants depending only on $\theta$. These estimates
extend to arcwise $\theta$-Hilbertian spaces, and also to the setting of
Ferenczi's uniformly convex hereditarily indecomposable space
$\mathcal F_2$, obtaining that its sphere is bi-H\"older homeomorphic to that of
$\ell_2$.
We also obtain bi-H\"older
embeddings of the spheres of uniformly curved spaces of
power type \cite{Pisier08} into spheres of Hilbert spaces, and of the
spheres of Ferenczi's spaces $\mathcal F_p$ into the sphere of
$\ell_2$.
\end{abstract}

\maketitle

\makeatletter
\begingroup
\hypersetup{hidelinks}
\renewcommand*{\l@section}{\@tocline{1}{.35\baselineskip}{0pt}{}{\bfseries}}
\renewcommand*{\l@subsection}{\@tocline{2}{0pt}{1.5em}{2.5em}{\small}}
\vspace{-1pt}
\tableofcontents
\vspace{1pt}
\endgroup
\makeatother

\section{Introduction}\label{sec:introduction}

Classifying Banach spaces based on the nonlinear geometry of their unit
spheres leads to the question of when their spheres are
uniformly homeomorphic, that is, admit a bijection between them that is
uniformly continuous in both directions.

Denoting the unit sphere of a Banach space $X$ by $S_X$, a classical construction is
the Mazur map \cite{Mazur1929}
$M:S_{L_p}\to S_{L_q}$, given by
\[
    M(f)=\operatorname{sgn}(f)|f|^{p/q},
\]
which is a uniform homeomorphism for $1\leq p,q<\infty$.
In the separable case, it reads as the spheres of all $\ell_p$ spaces
being uniformly homeomorphic, for $1\leq p<\infty$.
This raises the question of which other separable infinite-dimensional
Banach spaces have their spheres uniformly homeomorphic to
$S_{\ell_2}$.

Odell and Schlumprecht \cite{OdellSchlumprecht1994}
proved that, for an infinite-dimensional Banach space $X$ with an
unconditional basis, $S_X$ is uniformly homeomorphic to $S_{\ell_2}$
if and only if $X$ does not contain $\ell_\infty^n$'s uniformly.
Chaatit \cite{Chaatit1995} extended this
classification to all separable infinite-dimensional Banach lattices.

For general separable Banach spaces, the absence of uniform copies of
$\ell_\infty^n$ remains necessary, by a result of Enflo
\cite{Enflo1969}, but it is not sufficient.
James's nonoctahedral space \cite{James1974} does not contain
$\ell_\infty^n$'s uniformly, but its sphere is not uniformly
homeomorphic to $S_{\ell_2}$ \cite[Ex.~9.23]{BenyaminiLindenstrauss2000}.
A natural stronger hypothesis that was considered is uniform convexity.
However, Cheng and Wang \cite{ChengWang2026} very recently showed
that even under this hypothesis, the sphere need not admit a uniform
embedding into a Hilbert space.

A useful tool
for constructing uniform homeomorphisms between spheres is complex interpolation,
since Daher proved that, under suitable compatibility and uniform convexity
assumptions, the spheres of spaces in the interior of an
interpolation scale are uniformly homeomorphic, first for interpolation of
couples \cite{Daher} and later for interpolation of families
\cite{DaherFamilies}, without providing explicit bounds
for the moduli of continuity of these maps.

In this paper, we obtain bounds for the moduli of continuity of
the Daher map and its inverse in terms of the moduli of convexity and smoothness
of the interpolation spaces. With this, we obtain bi-H\"older estimates for
homeomorphisms onto spheres of Hilbert spaces by applying Daher's construction to classes of spaces
introduced by Pisier \cite{Pisier08}. For $0<\theta<1$, a finite-dimensional
space is called \emph{$\theta$-Euclidean} if it is isometric to the
interpolation space at the center of the disk associated with a family
whose boundary spaces are Hilbertian on a subset of measure
at least $\theta$. If this subset can be chosen to be an arc of measure
$\theta$, the space is called \emph{arcwise $\theta$-Euclidean}.

We show that for any $n$-dimensional arcwise
$\theta$-Euclidean space $X$, there exists a bi-H\"older homeomorphism
$\Phi:S_X\to S_{\ell_2^n}$ with moduli of continuity satisfying
\begin{equation}\label{eq:introduction-sphere-estimates}
    \omega_\Phi(t)\leq A_\theta t^{1/(2-\theta)},
    \qquad
    \omega_{\Phi^{-1}}(t)\leq B_\theta t^\theta,
    \qquad 0\leq t\leq2,
\end{equation}
where the constants depend only on $\theta$.

The proof first represents $X$ by a strongly compatible interpolation
family on a strip, with Euclidean spaces on the right boundary. Then, we show that interpolating a family of spaces on one
side of the strip with their corresponding antiduals on the other
side yields Euclidean spaces on the middle line. This allows us to
extend the initial family by antiduality and use reiteration to identify $X$ with an
interpolation space inside a larger strip, with both $X$ and the Euclidean
spaces appearing at interior points. Finally, Harnack's inequality, combined with estimates for
the moduli of convexity and smoothness, yields the asserted bounds for the
corresponding Daher map.

Since the estimates in \eqref{eq:introduction-sphere-estimates}
do not depend upon the dimension $n$, they yield a bi-H\"older homeomorphism
between the sphere of Ferenczi's uniformly convex hereditarily
indecomposable space, $\mathcal F_2$, and $S_{\ell_2}$. Hereditary indecomposability implies
that this space contains no unconditional basic sequence, therefore, this provides a
sphere homeomorphism beyond the Banach lattice setting of Chaatit's theorem.

The result above is particular to Ferenczi space $\mathcal F_2$,
which is constructed through interpolation of families on the strip with
$\ell_2$ on the right boundary. For the spaces $\mathcal F_p$, $p\ne2$,
which are constructed instead using $\ell_p$, we do not
have available the extension of the family by antiduality. However,
we can still obtain the weaker result of a bi-H\"older embedding of
$S_{\mathcal F_p}$ into the sphere of an $L_p$ space, and the Mazur map then gives a bi-H\"older embedding
into $S_{\ell_2}$.

Pisier also defines a $\theta$-Hilbertian (respectively,
arcwise $\theta$-Hilbertian) space as a space that is isometric to an
ultraproduct of $\theta$-Euclidean (respectively, arcwise
$\theta$-Euclidean) spaces. Passing the estimates
\eqref{eq:introduction-sphere-estimates} to the ultraproduct, we obtain a
bi-H\"older homeomorphism between the sphere of every arcwise
$\theta$-Hilbertian space and the sphere of a Hilbert space.

For subquotients of arcwise $\theta$-Hilbertian spaces,
we obtain the weaker conclusion that their spheres admit bi-H\"older
embeddings into the spheres of Hilbert spaces.
Pisier \cite{Pisier08} showed that the spaces isomorphic to
subquotients of arcwise $\theta$-Hilbertian spaces for some $0<\theta<1$ are exactly
the uniformly curved spaces of power type (uniform curvature is of
particular interest in coarse geometry, since it rules out coarse embeddings
of expander families with uniform control~\cite{Pisier08}).
It follows that the sphere of every uniformly curved space of power type
admits a bi-H\"older embedding into the sphere of a Hilbert space.

\section{Preliminaries}\label{sec:preliminaries}

We recall the basic definitions used in the paper,
describe the complex interpolation method for families of Banach spaces,
establish results on minimal functions and reiteration,
and finally give some estimates for the
moduli of convexity and smoothness of interpolation spaces.

All Banach spaces are complex unless stated otherwise.

For a Banach space $X$, we write $S_X$ for its unit sphere.
We write $|\cdot|_2$ for the usual Euclidean norm and
$\ell_2^n=(\mathbb C^n,|\cdot|_2)$.
A Banach space is said to be \emph{Hilbertian} if it is isometric to a Hilbert space,
and we use the convention that inner products are linear in the first variable.

Let $\mathbb D=\{z\in\mathbb C:|z|<1\}$ be the unit disk.
We write $\mathbb S=\{z\in\mathbb C:0<\nobreak\operatorname{Re}z<\nobreak1\}$ for the strip, with boundary lines $\mathbb S_j=j+i\mathbb R$, $j=0,1$,
so $\partial\mathbb S=\mathbb S_0\cup\mathbb S_1$.
We also write $\mathbb S^{(2)}=\{z\in\mathbb C:0<\nobreak\operatorname{Re}z<\nobreak2\}$.

For a Banach space $X$, its \emph{modulus of convexity} is defined by
\[
    \delta_X(\varepsilon)
    =\inf\left\{1-\left\|\frac{x+y}{2}\right\|_X:
        x,y\in S_X,\ \|x-y\|_X\geq\varepsilon\right\},
    \qquad 0\leq\varepsilon\leq2.
\]
The space $X$ is \emph{uniformly convex} if
$\delta_X(\varepsilon)>0$ for every $0<\varepsilon\leq2$.

Let $\Omega\subseteq\partial\mathbb S$ be measurable. The family
$(X_w)_{w\in\Omega}$ is called \emph{equi-uniformly convex}
\cite[Definition~1.6]{DaherFamilies} if
there is a function $\delta:[0,2]\to[0,1]$, positive on $(0,2]$, such that
\[
 \delta_{X_w}(\varepsilon)\geq\delta(\varepsilon),
 \qquad w\in\Omega,\quad 0\leq\varepsilon\leq2.
\]
The family is \emph{equi-uniformly convex almost everywhere} on $\Omega$ if
this condition holds for almost every $w\in\Omega$.

Also, the \emph{modulus of smoothness} of $X$ is defined as
\[
    \rho_X(t)=\sup\left\{
    \frac{\|a+tb\|_X+\|a-tb\|_X}{2}-1 : a,b\in S_X
    \right\},
    \qquad t\geq0.
\]

The space $X$ is \emph{uniformly smooth} if
$\rho_X(t)/t\to0$ as $t\to0^+$.
These two notions are related, since $X$ is uniformly convex
(respectively, uniformly smooth) if and only if $X^*$ is uniformly
smooth (respectively, uniformly convex)
\cite{LindenstraussTzafriri1979}.

For a map $f:A\to Y$, where $A\subseteq X$ and $X,Y$ are normed spaces,
its \emph{modulus of continuity} is
\[
    \omega_f(t)=\sup\bigl\{\|f(x)-f(y)\|_Y:
        x,y\in A,\ \|x-y\|_X\leq t\bigr\},
    \qquad t\geq0.
\]

\subsection{Modulus of curvature}
\label{subsec:pisier-modulus}

We recall Pisier's modulus of curvature and his definitions of curved, fully curved, and uniformly curved Banach spaces \cite{Pisier08}.

For a Banach space $X$, write $\ell_2^n(X)$ for $X^n$
with norm $\|(x_j)\|=(\sum_{j=1}^n\|x_j\|_X^2)^{1/2}$.
For $T=(t_{ij})\in M_n(\mathbb C)$, set $|T|=(|t_{ij}|)$ and
define $T_X:\ell_2^n(X)\to\ell_2^n(X)$ by
\[
    T_X(x_j)_{j=1}^n
    =\left(\sum_{j=1}^n t_{ij}x_j\right)_{i=1}^n.
\]
We use operator norms on $\ell_2^n$ for $T$ and $|T|$, and on
$\ell_2^n(X)$ for $T_X$.

\begin{definition}[Modulus of curvature, {\cite{Pisier08}}]
\label{def:pisier-modulus}
    For $0<\varepsilon<1$, define
    \[
        \Delta_X(\varepsilon)
        =\sup_{n\geq1}\sup\left\{
            \|T_X\|:T\in M_n(\mathbb C),\quad
            \|T\|\leq\varepsilon,\quad \||T|\|\leq1
        \right\}.
    \]
\end{definition}

\begin{definition}[Pisier, {\cite{Pisier08}}]
\label{def:pisier-curvature}
    A Banach space $X$ is called
    \begin{enumerate}
        \item \emph{curved} if $\Delta_X(\varepsilon_0)<1$ for
        some $0<\varepsilon_0<1$;
        \item \emph{fully curved} if $\Delta_X(\varepsilon)<1$
        for every $0<\varepsilon<1$;
        \item \emph{uniformly curved} if
        $\Delta_X(\varepsilon)\to0$ as $\varepsilon\to0^+$.
    \end{enumerate}
\end{definition}

We introduce the following terminology for another property
defined by Pisier \cite{Pisier08}.

\begin{definition}
\label{def:uniform-curvature-power-type}
    Let $\alpha>0$. A Banach space $X$ is called
    \emph{uniformly curved of power type $\alpha$} if
    \[
        \Delta_X(\varepsilon)=O(\varepsilon^\alpha)
        \qquad(\varepsilon\to0^+).
    \]
    Explicitly, there exist $C>0$ and $0<\varepsilon_0<1$ such
    that $\Delta_X(\varepsilon)\leq C\varepsilon^\alpha$ whenever
    $0<\varepsilon<\varepsilon_0$.
\end{definition}

Every Banach space that is uniformly curved of power type $\alpha$
is uniformly curved.

\subsection{Interpolation of families}
\label{subsec:interpolation-families}

For $a\in\mathbb S$, consider the following conformal bijection satisfying $\varphi_a(a)=0$:
\begin{equation}\label{eq:strip-disk-map}
    \varphi_a:\mathbb S\longrightarrow\mathbb D,
    \qquad
    \varphi_a(w)=\frac{e^{i\pi w}-e^{i\pi a}}
                         {e^{i\pi w}-e^{-i\pi\overline a}}.
\end{equation}

For $z\in\mathbb D$, the Poisson measure $\mu_z^{\mathbb D}$
on $\partial\mathbb D$ is given by the Poisson kernel
\[
    P^{\mathbb D}(z,t)=\frac{1}{2\pi}\frac{1-|z|^2}{|e^{it}-z|^2},
    \qquad d\mu_z^{\mathbb D}(e^{it})=P^{\mathbb D}(z,t)\,dt,
\]
where $0\leq t<2\pi$. We write $m=\mu_0^{\mathbb D}$ for normalized
Lebesgue measure on $\partial\mathbb D$.

For $z\in\mathbb S$, the Poisson measure $\mu_z$ on $\partial\mathbb S$
is obtained from $m$ via the conformal map $\varphi_z$. For $z=x+iy$,
the measures $\mu_{z,j}$ on $\mathbb R$ corresponding to the
boundary lines $\mathbb S_j$, $j=0,1$, satisfy
$d\mu_{z,j}(t)=P_j(z,t)\,dt$, where
\[
    P_j(z,t)
    =
    \frac{
        e^{\pi(y-t)}\sin(\pi x)
    }{
        \sin^2(\pi x)
        +
        \bigl(\cos(\pi x)-(-1)^j e^{\pi(y-t)}\bigr)^2
    }.
\]
We have
$\mu_{z,0}(\mathbb R)=1-\operatorname{Re}z$ and
$\mu_{z,1}(\mathbb R)=\operatorname{Re}z$.

Denote the
canonical basis of $c_{00}$ by $(e_n)_{n\geq 1}$. For
$n\in\mathbb{N}$, set
\[
    E_n
    =
    \operatorname{span}\{e_1,\ldots,e_n\}
    \subset c_{00}.
\]

For $n\in\mathbb{N}$, let
$\pi_n:c_{00}\longrightarrow E_n$
be the canonical coordinate projection, and identify $E_n$ with
$\mathbb{C}^n$.

We call $F:\mathbb S\to c_{00}$ \emph{analytic} if it takes values
in some $E_n$ and is analytic as an $E_n$-valued function. Also, we say that $F$ \emph{admits boundary values} if its nontangential
limit $F_\partial(w)$ exists for almost every $w\in\partial\mathbb S$.

We define $\mathcal{A}_{\mathbb{S}}$ to be the set of analytic functions
$F:\mathbb{S}\to c_{00}$ admitting boundary values
such that $\int_{\partial\mathbb S}|F_\partial(w)|_2\,d\mu_{z_0}(w)<\infty$
for some (and therefore all) $z_0\in\mathbb S$, and satisfying the Poisson integral representation:
\[
    F(z)
    =
    \int_{\partial\mathbb{S}} F_\partial(w)\,d\mu_z(w),
    \qquad z\in\mathbb{S}.
\]

We define
\[
    \mathcal{A}_{\mathbb{S}}^n
    =
    \{\pi_n\circ F : F\in\mathcal{A}_{\mathbb{S}}\}.
\]

A family $(X_w)_{w\in\partial\mathbb S}$, where $X_w=(\mathbb C^n,\|\cdot\|_w)$,
is called \emph{measurable} if
$w\mapsto\|x\|_w$ is measurable on $\partial\mathbb S$ for every
$x\in\mathbb C^n$.

We write $H^1(\mathbb D;\mathbb C^n)$ for the space of analytic functions
$f:\mathbb D\to\mathbb C^n$ satisfying
\[
    \sup_{0<r<1}\int_0^{2\pi}|f(re^{it})|_2\,\frac{dt}{2\pi}<\infty,
\]
and $H^\infty(\mathbb D;\mathbb C^n)$ for the bounded analytic functions.

We use the strip formulation and the function class $\mathcal A_{\mathbb S}^n$
to work directly with Ferenczi's interpolation
families and to keep track of the assumptions on each boundary line.
The following lemma identifies, under a conformal
change of variables, the function space $\mathcal A_{\mathbb S}^n$ with the Hardy space $H^1$
on the disk. This correspondence will
allow us to transfer Hardy-space arguments to the strip and to check
that the minimal functions introduced below belong to $\mathcal A_{\mathbb S}^n$.

\begin{lemma}\label{lem:strip-hardy-correspondence}
    Fix $z_0\in\mathbb S$ and set $\tau=\varphi_{z_0}^{-1}$. Composition with $\tau$
    is a bijection from $\mathcal A_{\mathbb S}^n$ onto
    $H^1(\mathbb D;\mathbb C^n)$. If $f=F\circ\tau$, then
    $f_\partial=F_\partial\circ\tau_\partial$ almost everywhere.
    Moreover, for every measurable family
    $(X_w)_{w\in\partial\mathbb S}$, every $1\leq p<\infty$,
    and every $\zeta\in\mathbb D$,
    \[
        \int_{\partial\mathbb S}\|F_\partial(w)\|_w^p
            \,d\mu_{\tau(\zeta)}(w)
        =\int_{\partial\mathbb D}
            \|f_\partial(\eta)\|_{\tau_\partial(\eta)}^p
            \,d\mu_\zeta^{\mathbb D}(\eta).
    \]
\end{lemma}

\begin{proof}
        Conformal invariance of Poisson measure gives
    \begin{equation}\label{eq:poisson-strip-disk-change}
        \mu_{\tau(\zeta)}=(\tau_\partial)_*\mu_\zeta^{\mathbb D},
        \qquad \zeta\in\mathbb D.
    \end{equation}
    
    Let $F\in\mathcal A_{\mathbb S}^n$, and set
    $f=F\circ\tau$ and $h=F_\partial\circ\tau_\partial$.
    The function $h$ is integrable, since
    \eqref{eq:poisson-strip-disk-change} gives
    \[
        \int_{\partial\mathbb D}|h|_2\,dm
        =\int_{\partial\mathbb S}|F_\partial|_2\,d\mu_{z_0}<\infty.
    \]
    Applying the Poisson representation of $F$ at $\tau(\zeta)$
    and then \eqref{eq:poisson-strip-disk-change}  coordinatewise,
    we obtain, for every $\zeta\in\mathbb D$,
    \[
    \begin{aligned}
        f(\zeta)=F(\tau(\zeta))
        &=\int_{\partial\mathbb S}F_\partial(w)
            \,d\mu_{\tau(\zeta)}(w)\\
        &=\int_{\partial\mathbb D}F_\partial(\tau_\partial(\xi))
            \,d\mu_\zeta^{\mathbb D}(\xi)
        =\int_{\partial\mathbb D}h(\xi)
            \,d\mu_\zeta^{\mathbb D}(\xi).
    \end{aligned}
    \]
    Thus each coordinate of $f$ is holomorphic and is the Poisson
    integral of an $L_1$ function. By \cite[Theorem~3.1]{Duren1970},
    $f\in H^1(\mathbb D;\mathbb C^n)$, with boundary function $h$.

    Conversely, let $f\in H^1(\mathbb D;\mathbb C^n)$ and set
    $F=f\circ\tau^{-1}$. Since conformal changes of variables preserve
    nontangential boundary limits almost everywhere, $F$ admits boundary
    values satisfying $F_\partial\circ\tau_\partial=f_\partial$.
    Again by \cite[Theorem~3.1]{Duren1970}, $f_\partial\in L_1(m)$
    and $f$ is its Poisson integral. Applying
    \eqref{eq:poisson-strip-disk-change}  to $|F_\partial|_2$
    at $z_0=\tau(0)$, we obtain
    \[
        \int_{\partial\mathbb S}|F_\partial(v)|_2\,d\mu_{z_0}(v)
        =\int_{\partial\mathbb D}|f_\partial(\xi)|_2\,dm(\xi)<\infty.
    \]
    This proves the required boundary integrability of $F$.
    Now fix $z\in\mathbb S$ and put $\zeta=\tau^{-1}(z)$.
    The Poisson representation of $f$
    and \eqref{eq:poisson-strip-disk-change}  applied coordinatewise give
    \[
    \begin{aligned}
        F(z)=f(\zeta)
        &=\int_{\partial\mathbb D}f_\partial(\xi)
            \,d\mu_\zeta^{\mathbb D}(\xi)\\
        &=\int_{\partial\mathbb D}F_\partial(\tau_\partial(\xi))
            \,d\mu_\zeta^{\mathbb D}(\xi)
        =\int_{\partial\mathbb S}F_\partial(v)\,d\mu_z(v).
    \end{aligned}
    \]
    Therefore $F\in\mathcal A_{\mathbb S}^n$. Also, the composition
    map is a bijection and the integral identity in the statement holds.
    Indeed, apply \eqref{eq:poisson-strip-disk-change} 
    to the function $w\mapsto\|F_\partial(w)\|_w^p$:
    \[
    \begin{aligned}
        \int_{\partial\mathbb S}\|F_\partial(w)\|_w^p
            \,d\mu_{\tau(\zeta)}(w)
        &=\int_{\partial\mathbb D}
            \|F_\partial(\tau_\partial(\xi))\|_{\tau_\partial(\xi)}^p
            \,d\mu_\zeta^{\mathbb D}(\xi)\\
        &=\int_{\partial\mathbb D}
            \|f_\partial(\xi)\|_{\tau_\partial(\xi)}^p
            \,d\mu_\zeta^{\mathbb D}(\xi).
    \end{aligned}
    \]
\end{proof}

\begin{definition}\label{def:outer-function}
An analytic function $h:\mathbb{D}\to\mathbb{C}$ satisfying
$h(z)\neq0$ for every $z\in\mathbb{D}$
is called \emph{outer} if it admits boundary values,
$\log|h_\partial|\in L_1(m)$, and
\[
    \log|h(z)|
    =\int_{\partial\mathbb{D}}\log|h_\partial(w)|
        \,d\mu_z^{\mathbb{D}}(w),
    \qquad z\in\mathbb{D}.
\]
\end{definition}
By \cite{GarciaRoss2013}, the outer functions on $\mathbb D$ are precisely
the functions of the form
\begin{equation}\label{eq:outer-disk-representation}
 h(z)=c\exp\left(
   \int_{\partial\mathbb D}\frac{w+z}{w-z}\,\varphi(w)\,dm(w)
 \right),
 \qquad |c|=1,\quad \varphi\in L_1(m;\mathbb R).
\end{equation}

An analytic function $h$ on $\mathbb S$ is \emph{outer} if $h\circ\tau$ is
outer on $\mathbb D$, where $\tau:\mathbb D\to\mathbb S$ is conformal.
By \eqref{eq:poisson-strip-disk-change},
\begin{equation}\label{eq:outer-strip-modulus}
 \log|h(z)|
 =\int_{\partial\mathbb S}\log|h_\partial(w)|\,d\mu_z(w),
 \qquad z\in\mathbb S.
\end{equation}

\begin{definition}[Pisier \cite{Pisier08}]\label{defCompatibleFamily}
    A measurable family $(X_w)_{w\in\partial\mathbb S}$
    is called \emph{compatible} if there exist
    measurable functions
    $c,C:\partial\mathbb{S}\longrightarrow(0,\infty)$
    and a point $z_0\in\mathbb{S}$ such that
    $\log c,\log C\in L_1(\partial\mathbb{S},\mu_{z_0})$
    and
    \[
        c(w)|x|_2
        \leq
        \|x\|_w
        \leq
        C(w)|x|_2,
        \qquad
        x\in\mathbb{C}^n,
    \]
    for $\mu_{z_0}$-almost every $w\in\partial\mathbb{S}$.

    The family is called \emph{strongly compatible}
    if the comparison functions can be chosen constant,
    $c\equiv c_0$ and $C\equiv C_0$, with $0<c_0\leq C_0<\infty$.
\end{definition}

The following result is the finite-dimensional interpolation theorem of
Coifman, Cwikel, Rochberg, Sagher and Weiss, in the strip formulation used by
Ferenczi \cite{CCRSW_finite,Ferenczi}.

\begin{theorem}[CCRSW \cite{CCRSW_finite}] \label{interpolationFamilies}
Let $(X_w)_{w\in\partial\mathbb S}$ be a compatible family
of norms on $\mathbb C^n$, and let $z\in\mathbb S$.

For $1\leq p<\infty$ and $x\in\mathbb{C}^n$, set
\[
    \|x\|_z
    =
    \inf
    \left\{
        \left(
            \int_{\partial\mathbb{S}}
                \|F_\partial(w)\|_w^p\,d\mu_z(w)
        \right)^{1/p}
        :
        F\in\mathcal{A}_{\mathbb{S}}^n,
        \ F(z)=x
    \right\}.
\]

The value of this infimum is independent of $p$ and defines a norm
$\|\cdot\|_z$ on $\mathbb C^n$.
\end{theorem}

We call
$X_z=(\mathbb C^n,\|\cdot\|_z)$ the \emph{interpolation space} of the family
at $z$.

Compatibility, strong compatibility and interpolation on
$\mathbb D$ are defined analogously.

\begin{definition}[CCRSW \cite{CCRSW_finite}]
    Let $(X_w)_{w\in\partial\mathbb S}$ be a compatible
    family, $z\in\mathbb{S}$ and $x\in X_z$. A function
    $F\in\mathcal{A}_{\mathbb{S}}^n$
    is called a \emph{minimal function} of $x$ at $z$ if
    $F(z)=x$
    and
    \[
        \|F_\partial(w)\|_w=\|x\|_z
    \]
    for $\mu_z$-almost every $w\in\partial\mathbb{S}$.

\end{definition}

We will call a family an \emph{optimal interpolation family} if, for every
$z\in\mathbb{S}$ and every $x\in X_z$, there exists a unique minimal
function of $x$ at $z$. In this case, we denote this function by
$F_{z,x}$.

\begin{definition}\label{def:daher-map}
Let
$(X_w)_{w\in\partial\mathbb S}$ be a strongly compatible optimal interpolation
family.
For $z_0,z_1\in\mathbb S$, we define the
\emph{Daher map} associated with this family by
\[
    \phi_{z_0,z_1}:S_{X_{z_0}}\longrightarrow S_{X_{z_1}},
    \qquad \phi_{z_0,z_1}(x)=F_{z_0,x}(z_1),
\]
where $F_{z_0,x}$ is the unique minimal function of $x$ at $z_0$ for this
family.
\end{definition}

All the preceding definitions and constructions extend to
$\mathbb S^{(2)}$ by the rescaling $w\mapsto w/2$.

\subsection{Minimal functions and reiteration}
\label{subsec:minimal-functions-uniform-convexity}

For a strongly compatible family $(X_w)_{w\in\partial\mathbb S}$,
every minimal function is bounded. Indeed, let $F$ be a minimal function
of $x$ at $z$, and let $c_0>0$ be a lower comparison
constant. Then

\[
    |F_\partial(w)|_2\leq c_0^{-1}\|F_\partial(w)\|_w
    =c_0^{-1}\|x\|_z
\]
for almost every $w\in\partial\mathbb S$. By the Poisson
representation, we have that
\[
    |F(\zeta)|_2
    \leq\int_{\partial\mathbb S}|F_\partial(w)|_2\,d\mu_\zeta(w)
    \leq c_0^{-1}\|x\|_z,
    \qquad \zeta\in\mathbb S.
\]

The existence theorem for minimal functions of CCRSW \cite[Theorem~I]{CCRSW_finite}
is proven in their Hardy-space formulation. For a merely compatible family, its minimal
function need not belong to $H^1$, and hence need
not belong to $\mathcal A_{\mathbb S}^n$ under the correspondence
of Lemma~\ref{lem:strip-hardy-correspondence}. Thus, their result does not directly provide existence for our definition
of a minimal function. However, strong compatibility solves this issue, as shown below.

\begin{lemma}[Existence of minimal functions]
\label{lem:existence-minimal-functions}
    Suppose that the family
    $(X_w)_{w\in\partial\mathbb S}$
    is strongly compatible. Then, for every $z\in\mathbb{S}$ and every
    $x\in X_z$, there exists a minimal function of $x$ at $z$ in
    $\mathcal{A}_{\mathbb{S}}^n$.
\end{lemma}

\begin{proof}

    Choose constants $0<c_0\leq C_0<\infty$ such that
    \[
        c_0|v|_2\leq\|v\|_w\leq C_0|v|_2,
        \qquad v\in\mathbb{C}^n,
    \]
    for almost every $w\in\partial\mathbb{S}$. Fix $z\in\mathbb{S}$
    and $x\in X_z$, and set $\tau=\varphi_z^{-1}$,
    with $\varphi_z$ as in \eqref{eq:strip-disk-map}.
    Write $\tau_\partial$ for its boundary values. Then $\tau(0)=z$ and
    $\mu_z=(\tau_\partial)_*m$.

By Lemma~\ref{lem:strip-hardy-correspondence}, the definition of
    the interpolation norm with $p=1$ becomes
    \[
        \|x\|_z
        =\inf\left\{
            \int_{\partial\mathbb{D}}
                \|f_\partial(\zeta)\|_{\tau_\partial(\zeta)}\,dm(\zeta):
            f\in H^1(\mathbb{D};\mathbb{C}^n),\quad f(0)=x
        \right\},
    \]
    where $f_\partial$ denotes the boundary function of $f$.

    Apply the definitions in \cite[Section~3]{CCRSW_finite}
    to the boundary norms $\|\cdot\|_{\tau_\partial(\zeta)}$.
    We may take $k_1\equiv c_0$ and $k_2\equiv C_0$, so their
    function $W_1$ is the constant $c_0$, and $W_2$ is the constant
    $C_0$.
    Hence
    \[
        H_1^1=H_\#^1=H^1(\mathbb{D};\mathbb{C}^n),
        \qquad
        H_1^\infty=H_\#^\infty=H^\infty(\mathbb{D};\mathbb{C}^n)
    \]
    as sets of analytic functions. Since the $H_\#^1$ norm is
    $\int_{\partial\mathbb{D}}\|f_\partial(\zeta)\|_{\tau_\partial(\zeta)}\,dm(\zeta)$,
    the infimum above is exactly their interpolation norm of $x$ at $0$.

    Theorem~I of \cite{CCRSW_finite} therefore provides
    $f\in H_\#^\infty=H^\infty(\mathbb{D};\mathbb{C}^n)$ such that
    \[
        f(0)=x,
        \qquad
        \|f_\partial(\zeta)\|_{\tau_\partial(\zeta)}=\|x\|_z
    \]
    for $m$-almost every $\zeta\in\partial\mathbb{D}$. Set
$F=f\circ\tau^{-1}$. Since $f\in H^\infty\subset H^1$,
    Lemma~\ref{lem:strip-hardy-correspondence} gives
    $F\in\mathcal A_{\mathbb S}^n$ and
    $F_\partial\circ\tau_\partial=f_\partial$ almost everywhere.
    Moreover, $F(z)=x$. Since $\mu_z=(\tau_\partial)_*m$,
    the boundary norm equality for $f$ gives
    \[
        \|F_\partial(w)\|_w=\|x\|_z
    \]
    for $\mu_z$-almost every $w\in\partial\mathbb{S}$. Hence $F$
    is a minimal function of $x$ at $z$.
\par
\end{proof}

\begin{lemma}\label{lem:coherence}
Let $(X_w)_{w\in\partial\mathbb S}$ be a strongly compatible family.
Let $z_0\in\mathbb S$, $x\in S_{X_{z_0}}$, and let $F$ be a minimal function
for $x$ at $z_0$. If $\lambda\in S_{X_{z_0}^*}$ satisfies $\lambda(x)=1$,
then every minimal function $U$ for $\lambda$ at $z_0$ with respect to
the dual family satisfies
\[
 \|U(z)\|_{X_z^*}=U(z)(F(z))=1,\qquad z\in\mathbb S.
\]
In particular,
\[
 \|F(z)\|_{X_z}=1,\qquad z\in\mathbb S.
\]
\end{lemma}

\begin{proof}
Let $F$ be a minimal function of $x$ at $z_0$, and choose
$\lambda\in S_{X_{z_0}^*}$ with
$\lambda(x)=1$.
The dual family $(X_w^*)_{w\in\partial\mathbb S}$
is also strongly compatible, with comparison constants $C_0^{-1}$
and $c_0^{-1}$.
By Lemma~\ref{lem:existence-minimal-functions}, let $U$ be any minimal
function for $\lambda$ at $z_0$ with respect to the dual family.
The interpolation infimum formula, together with the
duality theorem \cite[Theorem~II]{CCRSW_finite}, gives
\[
 \|F(z)\|_{X_z}\leq1,\qquad
 \|U(z)\|_{X_z^*}\leq1,\qquad z\in\mathbb S.
\]
Since the function $z\mapsto U(z)(F(z))$ is analytic, has modulus at
most one and equals one at $z_0$, the maximum modulus principle
gives $U(z)(F(z))=1$, for every $z\in\mathbb S$. Hence
\[
 1=|U(z)(F(z))|
 \leq\|U(z)\|_{X_z^*}\|F(z)\|_{X_z}\leq1.
\]
Thus $\|F(z)\|_{X_z}=\|U(z)\|_{X_z^*}=1$.
\end{proof}

\begin{corollary}\label{cor:daher-coherence}
For a strongly compatible optimal family, the Daher maps satisfy
\[
 \phi_{z_1,z_2}\circ\phi_{z_0,z_1}=\phi_{z_0,z_2},
 \qquad
 \phi_{z_0,z_1}^{-1}=\phi_{z_1,z_0},
 \qquad z_0,z_1,z_2\in\mathbb S.
\]
\end{corollary}

\begin{proof}
Let $x\in S_{X_{z_0}}$ and put $y=F_{z_0,x}(z_1)$.
By Lemma~\ref{lem:coherence}, $\|y\|_{X_{z_1}}=1$.
Since $F_{z_0,x}$ is minimal for $x$ at $z_0$, we have
$\|(F_{z_0,x})_\partial(w)\|_w=\|x\|_{X_{z_0}}=1=\|y\|_{X_{z_1}}$
for almost every $w\in\partial\mathbb S$. Thus $F_{z_0,x}$ is also
minimal for $y$ at $z_1$. By uniqueness, $F_{z_1,y}=F_{z_0,x}$, so
\[
 \phi_{z_1,z_2}(\phi_{z_0,z_1}(x))
 =F_{z_1,y}(z_2)=F_{z_0,x}(z_2)=\phi_{z_0,z_2}(x).
\]
Taking $z_2=z_0$ gives
$\phi_{z_1,z_0}\circ\phi_{z_0,z_1}=\operatorname{Id}_{S_{X_{z_0}}}$.
Interchanging $z_0$ and $z_1$ gives the identity in the other order.
\end{proof}

The reiteration theorem in \cite[Corollary~4.2]{CCRSW_finite} is stated
for subdomains whose closures lie inside the original domain, however, our later
use in Proposition~\ref{prop:arcwise-extended-family} restricts
interpolation from $\mathbb S^{(2)}$ to $\mathbb S$, which shares the
boundary line $\mathbb S_0$. For this reason, we prove reiteration allowing shared boundary lines.

\begin{lemma}[Reiteration]\label{lem:restriction-reiteration}
    Let $(X_w)_{w\in\partial\mathbb S}$ be a strongly compatible
    family. For $0\leq a<b\leq1$, set
    \[
        \mathbb{S}_{a,b}
        =\{z\in\mathbb{C}:a<\operatorname{Re}z<b\}.
    \]
    The family $(X_w)_{w\in\partial\mathbb S_{a,b}}$ is strongly
    compatible. If $Y_z$ denotes its interpolation spaces on
    $\mathbb S_{a,b}$, then
    \[
        Y_z=X_z\quad\text{isometrically},
        \qquad z\in\mathbb S_{a,b}.
    \]
\end{lemma}

\begin{proof}
    Let $0<c_0\leq C_0<\infty$ be the
    comparison constants for the original boundary family, and write
    $Y_w=X_w$ for $w\in\partial\mathbb S_{a,b}$.
    The class $\mathcal{A}_{\mathbb{S}_{a,b}}^n$ is understood as the
    affine rescaling of $\mathcal{A}_{\mathbb{S}}^n$.
    We denote the corresponding rescaled Poisson measures
    by $\mu_z^{\mathbb S_{a,b}}$.

    These constants extend to the interior:
    \begin{equation}\label{eq:reiteration-interior-comparison}
        c_0|x|_2\leq\|x\|_{X_\zeta}\leq C_0|x|_2,
        \qquad \zeta\in\mathbb{S},\quad x\in\mathbb{C}^n.
    \end{equation}
    Indeed, fix $\zeta\in\mathbb S$ and $x\in\mathbb C^n$.
    The definition of the interpolation norm with $p=1$, applied
    to the constant function equal to $x$, gives
    \[
        \|x\|_{X_\zeta}
        \leq\int_{\partial\mathbb S}\|x\|_{X_w}\,d\mu_\zeta(w)
        \leq C_0|x|_2.
    \]
    For the lower bound, let $G\in\mathcal A_{\mathbb S}^n$ satisfy
    $G(\zeta)=x$. Its Poisson representation gives
    \[
    \begin{aligned}
        c_0|x|_2
        &=c_0\left|\int_{\partial\mathbb S}
            G_\partial(w)\,d\mu_\zeta(w)\right|_2\\
        &\leq c_0\int_{\partial\mathbb S}
            |G_\partial(w)|_2\,d\mu_\zeta(w)
        \leq\int_{\partial\mathbb S}
            \|G_\partial(w)\|_{X_w}\,d\mu_\zeta(w).
    \end{aligned}
    \]
    Since this holds for every such $G$, taking the infimum gives
    $c_0|x|_2\leq\|x\|_{X_\zeta}$, proving
    \eqref{eq:reiteration-interior-comparison}.

Fix $x\in\mathbb C^n$ and $\xi\in\mathbb S$, and choose a minimal function
$F$ of $x$ at $\xi$.
For $x\ne0$, Lemma~\ref{lem:coherence} applied to $F/\|x\|_{X_\xi}$ gives
$\|F(\zeta)\|_{X_\zeta}=\|x\|_{X_\xi}$ for all $\zeta\in\mathbb S$.
For $x=0$, the equality follows from the Poisson representation.

    Hence,
    \[
        \|x\|_{X_\zeta}
        \leq\|F(\zeta)\|_{X_\zeta}+C_0|x-F(\zeta)|_2
        \leq\|x\|_{X_\xi}+C_0|x-F(\zeta)|_2.
    \]
    As $\zeta\to\xi$, the last term tends to zero. Thus
    $\zeta\mapsto\|x\|_{X_\zeta}$ is upper semicontinuous, hence
    Borel measurable. The induced norms are consequently measurable on
    each interior boundary line of $\mathbb{S}_{a,b}$ (on a shared
    boundary line, measurability is assumed). Together with the comparison
    bounds, this proves that $(Y_w)_{w\in\partial\mathbb S_{a,b}}$ is strongly compatible.

Now fix $z\in\mathbb S_{a,b}$ and $x\in\mathbb C^n$, and choose
a minimal function $F$ of $x$ at $z$. Since $F$ is bounded,
Lemma~\ref{lem:strip-hardy-correspondence}, after affine rescaling,
gives $G:=F|_{\mathbb S_{a,b}}\in\mathcal A_{\mathbb S_{a,b}}^n$.
For $w\in\partial\mathbb S_{a,b}\cap\mathbb S$, continuity of $F$ at $w$
gives $G_\partial(w)=F(w)$. Since $Y_w=X_w$,
Lemma~\ref{lem:coherence} gives
\[
    \|G_\partial(w)\|_{Y_w}=\|F(w)\|_{X_w}=\|x\|_{X_z}.
\]
For a.e.\ $w$ on a shared boundary line, $G_\partial(w)=F_\partial(w)$
and, since $Y_w=X_w$ and $F$ is minimal for $x$ at $z$,
\[
    \|G_\partial(w)\|_{Y_w}=\|F_\partial(w)\|_{X_w}=\|x\|_{X_z}.
\]
Since $G(z)=x$, using $G$ in the interpolation
infimum gives
\begin{equation}\label{eq:reiteration-restriction-inequality}
    \|x\|_{Y_z}\leq\|x\|_{X_z}.
\end{equation}

Since the dual family $(X_w^*)_{w\in\partial\mathbb S}$ is strongly
compatible, \eqref{eq:reiteration-restriction-inequality} also applies to it.

The duality theorem
    \cite[Theorem~II]{CCRSW_finite} identifies the interpolated
    dual spaces with $X_\zeta^*$, so the induced boundary family on the
    smaller strip is $(Y_w^*)_{w\in\partial\mathbb S_{a,b}}$, whose interpolation spaces are
    $Y_z^*$. Applying \eqref{eq:reiteration-restriction-inequality}
    to the dual family gives
    \[
        \|\lambda\|_{Y_z^*}\leq\|\lambda\|_{X_z^*},
        \qquad \lambda\in X_z^*.
    \]
    Taking dual norms yields $\|x\|_{X_z}\leq\|x\|_{Y_z}$, completing
    the proof.
\end{proof}

The following lemma will be used to establish uniqueness of minimal
functions under a strict convexity assumption for spaces on a part of the boundary.

\begin{lemma}\label{BoundaryUniqueness}
Let $z\in\mathbb S$, and let $F,G\in\mathcal A_{\mathbb S}^n$.
Suppose that there exists a measurable set $E\subseteq\partial\mathbb S$
such that $\mu_z(E)>0$ and
$F_\partial(w)=G_\partial(w)$ for $\mu_z$-almost every $w\in E$.
Then $F=G$.
\end{lemma}

\begin{proof}
Set $D=F-G$ and $\tau=\varphi_z^{-1}:\mathbb D\to\mathbb S$.
Then $\tau(0)=z$, and the definition of Poisson measure gives
\[
 m\bigl(\tau_\partial^{-1}(E)\bigr)=\mu_z(E)>0.
\]
By Lemma~\ref{lem:strip-hardy-correspondence},
$d=D\circ\tau\in H^1(\mathbb D;\C^n)$ and
$d_\partial=D_\partial\circ\tau_\partial$ almost everywhere.
Then we have $d_\partial=0$ $m$-a.e.\ on $\tau_\partial^{-1}(E)$.
The boundary uniqueness theorem for
$H^1$ functions \cite{Duren1970}, applied coordinatewise,
gives $d\equiv0$. Since $\tau$ is surjective, $F=G$.
\end{proof}

\begin{proposition}[Uniqueness of minimal functions]\label{OptimalFamily}
Let $(X_w)_{w\in\partial\mathbb S}$ be a strongly compatible family.
The family is optimal if either of the following conditions holds:
\begin{enumerate}[(i)]
\item There is a measurable set $A\subseteq\partial\mathbb S$ of positive
measure such that $X_w$ is strictly convex for almost every $w\in A$.
\item There is an $a\in(0,1)$ such that $X_{a+it}$ is strictly
convex for every $t\in\R$.
\end{enumerate}
\end{proposition}

\begin{proof}
Existence follows from Lemma~\ref{lem:existence-minimal-functions}.
Note that it suffices to prove uniqueness for $x\in S_{X_z}$ at any
$z\in\mathbb S$. Indeed, if $x\ne0$ and $F$ is minimal for $x$ at $z$,
then $F/\|x\|_{X_z}$ is minimal for $x/\|x\|_{X_z}$ at $z$.
If $x=0$, any minimal function vanishes by the Poisson representation.

Let $F,G$ be minimal functions of $x\in S_{X_z}$ at $z$ and put $H=(F+G)/2$.
Then $H(z)=x$ and $\|H_\partial(w)\|_w\leq1$ almost everywhere.
The interpolation infimum with $p=1$ gives
\[
 1=\|x\|_{X_z}
 \leq\int_{\partial\mathbb S}\|H_\partial(w)\|_w\,d\mu_z(w)\leq1.
\]
Thus $\|H_\partial(w)\|_w=1$ almost everywhere, so $H$ is minimal.

In case (i), we may use $\mu_z$ as the boundary measure
because all Poisson measures have the same null sets. Thus
$\mu_z(A)>0$ and $X_w$ is strictly convex for
$\mu_z$-almost every $w\in A$.
Since $F_\partial(w)$, $G_\partial(w)$, and their midpoint $H_\partial(w)$
all have norm one in $X_w$ for $\mu_z$-almost every $w\in A$,
strict convexity therefore gives $F_\partial(w)=G_\partial(w)$
for $\mu_z$-almost every $w\in A$.
Lemma~\ref{BoundaryUniqueness} gives $F=G$.

In case (ii), Lemma~\ref{lem:coherence} gives
$\|F(w)\|_{X_w}=\|G(w)\|_{X_w}=\|H(w)\|_{X_w}=1$ for
every $w=a+it$, $t\in\R$. Strict convexity gives $F(w)=G(w)$
on that line, and the identity theorem yields $F=G$ throughout
the strip.
\end{proof}

Write $\alpha_0(\theta)=1-\theta$ and $\alpha_1(\theta)=\theta$.
For $0<\theta<1$, $1\leq p<\infty$, and $F\in\mathcal A_{\mathbb S}^n$, set
    \[
        M_j(F)
        \coloneqq
        \frac{1}{\alpha_j(\theta)}
        \int_{\mathbb{R}}
            \|F_\partial(j+it)\|_{j+it}^p\,d\mu_{\theta,j}(t),
        \qquad j\in\{0,1\}.
    \]

The following estimate uses the argument of \cite[Lemma~1]{Ferenczi}.

\begin{lemma}\label{lem:product-boundary-means}
    Let $(X_w)_{w\in\partial\mathbb S}$ be a strongly compatible family, and let
    $0<\theta<1$ and $1\leq p<\infty$.
    If $F\in\mathcal A_{\mathbb S}^n$ and
    $M_0(F),M_1(F)<\infty$, then
    \[
        \|F(\theta)\|_\theta^p
        \leq
        M_0(F)^{1-\theta}M_1(F)^\theta.
    \]
    Moreover, for every $x\in\mathbb{C}^n$,
    \[
        \|x\|_\theta^p
        =
        \inf\bigl\{
            M_0(F)^{1-\theta}M_1(F)^\theta :
            F\in\mathcal{A}_{\mathbb{S}}^n,\ F(\theta)=x,\
            M_0(F),M_1(F)<\infty
        \bigr\}.
    \]
\end{lemma}

\begin{proof}
    Fix $F\in\mathcal{A}_{\mathbb{S}}^n$ with
    $M_0(F),M_1(F)<\infty$. For $u\in\mathbb{R}$, set
    \[
        G_u(z)=e^{u(z-\theta)}F(z).
    \]
    The scalar factor is bounded and analytic on $\mathbb{S}$. Since
$H^1(\mathbb D;\mathbb C^n)$ is stable under multiplication by
    bounded analytic scalar functions,
    Lemma~\ref{lem:strip-hardy-correspondence} gives the same stability
    for $\mathcal A_{\mathbb S}^n$. Hence
    $G_u\in\mathcal{A}_{\mathbb{S}}^n$.

    We have $G_u(\theta)=F(\theta)$. Thus
    Theorem~\ref{interpolationFamilies} gives
    \begin{equation}
        \label{eq:boundary-means-parameter-estimate}
        \|F(\theta)\|_\theta^p
        \leq (1-\theta)M_0(G_u)+\theta M_1(G_u)
        =(1-\theta)e^{-pu\theta}M_0(F)
          +\theta e^{pu(1-\theta)}M_1(F).
    \end{equation}
    If $M_0(F),M_1(F)>0$, choosing
    \[
        u=\frac1p\log\frac{M_0(F)}{M_1(F)}
    \]
    makes the right-hand side of
    \eqref{eq:boundary-means-parameter-estimate} equal to
    $M_0(F)^{1-\theta}M_1(F)^\theta$.
    Also, since estimate~\eqref{eq:boundary-means-parameter-estimate} holds for every
    $u\in\mathbb{R}$: if $M_0(F)=0$, it reduces to
    \[
        \|F(\theta)\|_\theta^p
        \leq \theta e^{pu(1-\theta)}M_1(F),
    \]
    whose right-hand side tends to zero as $u\to-\infty$.
    Similarly, if $M_1(F)=0$, letting $u\to+\infty$ in
    \eqref{eq:boundary-means-parameter-estimate} gives
    $\|F(\theta)\|_\theta^p=0$. Thus, in all cases,
    \begin{equation}
        \label{eq:boundary-means-product-estimate}
        \|F(\theta)\|_\theta^p
        \leq M_0(F)^{1-\theta}M_1(F)^\theta.
    \end{equation}

    Now fix $x\in\mathbb{C}^n$.
    For every $F\in\mathcal{A}_{\mathbb{S}}^n$ with $F(\theta)=x$
    and $M_0(F),M_1(F)<\infty$,
    inequality~\eqref{eq:boundary-means-product-estimate} gives
    \[
        \|x\|_\theta^p\leq M_0(F)^{1-\theta}M_1(F)^\theta.
    \]
    Then,
    \[
        \|x\|_\theta^p
        \leq
        \inf\bigl\{
            M_0(F)^{1-\theta}M_1(F)^\theta :
            F\in\mathcal{A}_{\mathbb{S}}^n,\ F(\theta)=x,\
            M_0(F),M_1(F)<\infty
        \bigr\}.
    \]
    By Lemma~\ref{lem:existence-minimal-functions},
    let $H\in\mathcal{A}_{\mathbb{S}}^n$ be a minimal function with
    $H(\theta)=x$ and
    \[
        \|H_\partial(w)\|_w=\|x\|_\theta
        \quad\text{for }\mu_\theta\text{-almost every }
        w\in\partial\mathbb{S}.
    \]
    Since $\mu_{\theta,j}(\mathbb{R})=\alpha_j(\theta)$,
    \[
        M_0(H)=M_1(H)=\|x\|_\theta^p,
    \]
    proving the equality.
\end{proof}

\subsection{Convexity and smoothness estimates}
\label{subsec:convexity-smoothness-estimates}

Cwikel--Reisner \cite{CwikelReisner} gave convexity and smoothness estimates
for complex interpolation couples. For convexity estimates for families,
see Vignati \cite{Vignati},
Salvatori--Vignati \cite{SalvatoriVignati}, and
Ferenczi \cite{Ferenczi}.
The convexity estimate below follows from
Lemma~\ref{lem:product-boundary-means}
and recovers Vignati's exponents for power-type bounds on one or
both boundary lines.

\begin{proposition}\label{prop:profiles}
Let $(X_w)_{w\in\partial\mathbb S}$ be a strongly compatible family.
For $0<\theta<1$ and $v\in\R$, the following estimates hold.
\begin{enumerate}[(i)]
\item For $j=0,1$, let $\beta_j:[0,2]\to[0,\infty)$ be continuous
and convex, with $\beta_j(0)=0$. Suppose that,
for almost every $u\in\R$,
\[
 \delta_{X_{j+iu}}(\varepsilon)\geq\beta_j(\varepsilon),
 \qquad 0\leq\varepsilon\leq2.
\]
Then, for $0\leq\varepsilon\leq2$,
\begin{equation}\label{eq:profile}
 \delta_{X_{\theta+iv}}(\varepsilon)\geq
 \inf\bigl\{
 (1-\theta)\beta_0(r_0)+\theta\beta_1(r_1) :
 0\leq r_0,r_1\leq2,\ r_0^{1-\theta}r_1^\theta\geq\varepsilon
 \bigr\}.
\end{equation}
\item For $j=0,1$, let $\gamma_j:(0,\infty)\to[0,\infty)$ and suppose
that, for almost every $u\in\R$,
\[
 \rho_{X_{j+iu}}(t)\leq\gamma_j(t),\qquad t>0.
\]
Then, for $\tau>0$,
\begin{equation}\label{eq:smoothness-profile}
 \rho_{X_{\theta+iv}}(\tau)
 \leq
 \inf\bigl\{
 (1-\theta)\gamma_0(t_0)+\theta\gamma_1(t_1) :
 t_0,t_1>0,\ t_0^{1-\theta}t_1^\theta=\tau
 \bigr\}.
\end{equation}
\end{enumerate}
\end{proposition}

\begin{proof}
By translation, it is enough to prove the estimates for $v=0$.
Let $x,y\in S_{X_\theta}$, and let $F,G$ be minimal functions
of $x,y$ at $\theta$, respectively.

(i) Fix $0\leq\varepsilon\leq2$ and suppose that
$\|x-y\|_{X_\theta}\geq\varepsilon$.
Set $r_j=M_j(F-G)$ for $j=0,1$, with $p=1$.
Since $\|F_\partial(w)\|_w=\|G_\partial(w)\|_w=1$
for almost every $w\in\partial\mathbb S$, the triangle inequality
gives $0\leq r_j\leq2$. Applying Lemma~\ref{lem:product-boundary-means}
to $F-G$ with $p=1$ gives
\[
 \|x-y\|_{X_\theta}\leq r_0^{1-\theta}r_1^\theta.
\]
Using the interpolation infimum for $(F+G)/2$ and Jensen's inequality yields
\begin{align*}
 1-\left\|\frac{x+y}{2}\right\|_{X_\theta}
 &\geq\sum_{j=0}^1\int_{\mathbb R}\left(
 1-\left\|\frac{F_\partial(j+iu)+G_\partial(j+iu)}{2}\right\|_{X_{j+iu}}
 \right)\,d\mu_{\theta,j}(u)\\
 &\geq\sum_{j=0}^1\int_{\mathbb R}
 \beta_j(\|F_\partial(j+iu)-G_\partial(j+iu)\|_{X_{j+iu}})
 \,d\mu_{\theta,j}(u)\\
 &\geq\sum_{j=0}^1\alpha_j(\theta)\beta_j(r_j).
\end{align*}
Taking the infimum over $x,y\in S_{X_\theta}$ with
$\|x-y\|_{X_\theta}\geq\varepsilon$ and using
$r_0^{1-\theta}r_1^\theta\geq\varepsilon$ gives \eqref{eq:profile}.

(ii) Fix $\tau>0$ and $t_0,t_1>0$ with $t_0^{1-\theta}t_1^\theta=\tau$.
Set $\lambda=\log(t_1/t_0)$ and define $G_\lambda\in\mathcal A_{\mathbb S}^n$
by $G_\lambda(z)=e^{\lambda(z-\theta)}G(z)$.
The functions $F\pm\tau G_\lambda$ take the values $x\pm\tau y$ at $\theta$.
For $j=0,1$ and almost every $u\in\R$, we have
\[
    \|\tau(G_\lambda)_\partial(j+iu)\|_{X_{j+iu}}
    =\tau e^{\lambda(j-\theta)}\|G_\partial(j+iu)\|_{X_{j+iu}}
    =\tau e^{\lambda(j-\theta)}=t_j.
\]
The interpolation infimum with $p=1$ and the smoothness
bounds give
\begin{align*}
 \frac{\|x+\tau y\|_{X_\theta}+\|x-\tau y\|_{X_\theta}}2-1
 &\leq \sum_{j=0}^1\int_{\R}\rho_{X_{j+iu}}(t_j)\,d\mu_{\theta,j}(u)\\
 &\leq \sum_{j=0}^1\alpha_j(\theta)\gamma_j(t_j).
\end{align*}
Taking the supremum over $x,y\in S_{X_\theta}$ and then the infimum
over $t_0,t_1$ gives \eqref{eq:smoothness-profile}.
\end{proof}

Suppose the family on one boundary line is equi-uniformly convex almost
everywhere. Let $\delta$ be a nondecreasing common lower bound for its
moduli of convexity, positive on $(0,2]$. Define
\[
 \beta(r)=\frac12\int_0^r\delta(u)\,du,\qquad 0\leq r\leq2.
\]
Since $\delta$ is nondecreasing, $\beta$ is continuous and convex.
Moreover, $\beta(r)\leq(r/2)\delta(r)\leq\delta(r)$, and $\beta$
is positive on $(0,2]$. Applying Proposition~\ref{prop:profiles}(i)
with $\beta_0=0$ and $\beta_1=\beta$ gives a lower bound for the modulus of convexity of each interior space,
and hence shows that each of them is uniformly convex.

When the bounds are of power type, the estimates take the following form.

\begin{proposition}\label{prop:power-geometry}
Let $(X_w)_{w\in\partial\mathbb S}$ be a strongly compatible family.
For $0<\theta<1$ and $v\in\R$, the following estimates hold.
\begin{enumerate}[(i)]
\item Suppose that for $j=0,1$ there are $C_j>0$ and $a_j\geq2$ such that,
for almost every $u\in\R$,
\[
 \delta_{X_{j+iu}}(\varepsilon)\geq C_j\varepsilon^{a_j},
 \qquad 0\leq\varepsilon\leq2.
\]
Then
\begin{equation}\label{eq:interior-uc}
 \delta_{X_{\theta+iv}}(\varepsilon)
 \geq C(\theta)\varepsilon^{a(\theta)},
 \qquad 0\leq\varepsilon\leq2,
\end{equation}
where
\[
 \frac1{a(\theta)}=\frac{1-\theta}{a_0}+\frac{\theta}{a_1},
 \qquad
 C(\theta)=\frac1{a(\theta)}
 (a_0C_0)^{(1-\theta)a(\theta)/a_0}
 (a_1C_1)^{\theta a(\theta)/a_1}.
\]

\item
Suppose that for almost every $u\in\R$,
\[
 \delta_{X_{1+iu}}(\varepsilon)\geq C_1\varepsilon^{a_1},
 \qquad 0\leq\varepsilon\leq2,
\]
with $C_1>0$ and $a_1\geq2$. Then
\begin{equation}\label{eq:one-profile}
 \delta_{X_{\theta+iv}}(\varepsilon)
 \geq \theta C_1\,2^{-a_1(1-\theta)/\theta}
 \varepsilon^{a_1/\theta},
 \qquad 0\leq\varepsilon\leq2.
\end{equation}
\item Suppose that for $j=0,1$ there are $K_j>0$ and $1\leq b_j\leq2$ such that,
for almost every $u\in\R$,
\[
 \rho_{X_{j+iu}}(\tau)\leq K_j\tau^{b_j},
 \qquad \tau\geq0.
\]
Then
\begin{equation}\label{eq:interior-us}
 \rho_{X_{\theta+iv}}(\tau)
 \leq K(\theta)\tau^{b(\theta)},
 \qquad \tau\geq0,
\end{equation}
where
\[
 \frac1{b(\theta)}=\frac{1-\theta}{b_0}+\frac{\theta}{b_1},
 \qquad
 K(\theta)=\frac1{b(\theta)}
 (b_0K_0)^{(1-\theta)b(\theta)/b_0}
 (b_1K_1)^{\theta b(\theta)/b_1}.
\]
\end{enumerate}
\end{proposition}

\begin{proof}
(i) Apply Proposition~\ref{prop:profiles}(i) with
$\beta_j(r)=C_jr^{a_j}$.
Let $\lambda_j=\alpha_j(\theta)a(\theta)/a_j$.
Since $\lambda_0+\lambda_1=1$,
the weighted AM--GM inequality
($u^{\lambda_0}v^{\lambda_1}\leq\lambda_0u+\lambda_1v$
for $u,v\geq0$) gives, for
$r_0,r_1\in[0,2]$ with $r_0^{1-\theta}r_1^\theta\geq\varepsilon$,
\begin{align*}
 \sum_j\alpha_j(\theta)C_jr_j^{a_j}
 &=\frac1{a(\theta)}
   \sum_j\lambda_j(a_jC_jr_j^{a_j})\\
 &\geq\frac1{a(\theta)}
   (a_0C_0r_0^{a_0})^{\lambda_0}(a_1C_1r_1^{a_1})^{\lambda_1}
 =C(\theta)
   (r_0^{1-\theta}r_1^\theta)^{a(\theta)}
 \geq C(\theta)\varepsilon^{a(\theta)}.
\end{align*}

(ii) Apply Proposition~\ref{prop:profiles}(i) with $\beta_0=0$ and
$\beta_1(r)=C_1r^{a_1}$. For every $0\leq r_0,r_1\leq2$ with
$r_0^{1-\theta}r_1^\theta\geq\varepsilon$,
\[
 r_1\geq2(\varepsilon/2)^{1/\theta}.
\]
Hence $\theta C_1r_1^{a_1}\geq
\theta C_1\,2^{-a_1(1-\theta)/\theta}\varepsilon^{a_1/\theta}$,
which gives \eqref{eq:one-profile}.

(iii) Let $\tau>0$ and take $\gamma_j(t)=K_jt^{b_j}$ in
Proposition~\ref{prop:profiles}(ii). Set $L=b(\theta)K(\theta)\tau^{b(\theta)}$
and $t_j=(L/(b_jK_j))^{1/b_j}$. The definitions of $b(\theta)$ and
$K(\theta)$ give $t_0^{1-\theta}t_1^\theta=\tau$. For this choice,
\[
 \sum_{j=0}^1\alpha_j(\theta)K_jt_j^{b_j}
 =\frac{L}{b(\theta)}=K(\theta)\tau^{b(\theta)}.
\]
This proves \eqref{eq:interior-us}. The case $\tau=0$ is immediate.

\end{proof}

The following lemma relates the moduli of convexity and
smoothness to norming functionals
(see also \cite{GasnikovTemlyakov2024}
for the smoothness estimate). We use it in
Section~\ref{sec:main-results} to estimate the moduli of continuity of
Daher maps.

\begin{lemma}\label{lem:norming-functional-moduli}
    Let $X$ be a Banach space, let $x,y\in S_X$, and let
    $f_y\in X^*$ be a norming functional for $y$. Then
    \[
        2\delta_X(\|x-y\|_X)\leq1-\operatorname{Re}f_y(x)
        \leq2\rho_X(\|x-y\|_X).
    \]
\end{lemma}

\begin{proof}
    By the definition of $\delta_X$,
    \[
        \frac{1+\operatorname{Re}f_y(x)}2
        =\operatorname{Re}f_y\!\left(\frac{x+y}2\right)
        \leq\left\|\frac{x+y}2\right\|_X
        \leq1-\delta_X(\|x-y\|_X).
    \]
    Rearranging gives the lower bound.

    If $x=y$, the upper bound is immediate. Otherwise, applying
    the definition of $\rho_X$ to the unit vectors $y$ and
    $(x-y)/\|x-y\|_X$, we obtain
    \[
        \begin{aligned}
            2\rho_X(\|x-y\|_X)
            &\geq\|x\|_X+\|2y-x\|_X-2=\|2y-x\|_X-1\\
            &\geq\operatorname{Re}f_y(2y-x)-1
             =1-\operatorname{Re}f_y(x).\qedhere
        \end{aligned}
    \]
\end{proof}

\section{Quantitative estimates for sphere maps}
\label{sec:main-results}

In this section we derive quantitative estimates for Daher maps between
spheres of interpolation spaces and for sphere embeddings obtained by
restricting the boundary values of minimal functions.

\subsection{Estimates for Daher maps}
\label{subsec:quantitative-daher-maps}

We obtain explicit bounds for the moduli of continuity of
Daher maps in terms of the moduli of convexity and smoothness.
These estimates complement Daher's result for interpolation of
families \cite{DaherFamilies}, in which he established the uniform
homeomorphism without giving explicit bounds for its moduli of continuity.

Andoni et al.~\cite{AndoniEtAl} study Daher maps between the
spheres of interpolation spaces from the finite-dimensional couple
$(X,\ell_2^n)$.
If $X$ has modulus of convexity of power type $p$, they obtain H\"older
bounds of exponent $1/p$ in both directions.

We recall Harnack's inequality in the strip formulation used below.
For $s,t\in\mathbb S$, put
\[
 c_{s,t}=\frac{1+|\varphi_s(t)|}{1-|\varphi_s(t)|},
\]
where $\varphi_s(t)=\frac{e^{i\pi t}-e^{i\pi s}}
{e^{i\pi t}-e^{-i\pi\overline s}}$.

\begin{lemma}
\label{lem:harnack-disk-strip}
    If $u\geq0$ is harmonic on $\mathbb S$, then, for every $s,t\in\mathbb S$,
    \begin{equation}\label{eq:harnack-general}
        c_{s,t}^{-1}u(s)\leq u(t)\leq c_{s,t}u(s).
    \end{equation}
    Consequently, if $u\geq0$ is harmonic on
    $\mathbb S^{(2)}$, then, for
    $0<\theta<1$,
    \begin{equation*}
        c_\theta^{-1}u(\theta)\leq u(1)\leq c_\theta u(\theta),
        \qquad c_\theta=\cot\!\left(\frac{\pi\theta}{4}\right).
    \end{equation*}
\end{lemma}

\begin{proof}
    For a nonnegative harmonic function $v$ on $\mathbb D$,
    Harnack's inequality for the disk \cite[Theorem~3.4]{AxlerBourdonRamey2001} gives
    \begin{equation}\label{eq:harnack-disk}
        \frac{1-|w|}{1+|w|}v(0)
        \leq v(w)\leq
        \frac{1+|w|}{1-|w|}v(0),\qquad w\in\mathbb D.
    \end{equation}

    For $u\geq0$ harmonic on $\mathbb S$, apply
    \eqref{eq:harnack-disk} to $v=u\circ\varphi_s^{-1}$ at
    $\varphi_s(t)$. Since $v(0)=u(s)$, this gives
    \eqref{eq:harnack-general}.

    For $u\geq0$ harmonic on $\mathbb S^{(2)}$, apply
    \eqref{eq:harnack-general} to $z\mapsto u(2z)$ at
    $s=\theta/2$ and $t=1/2$. By \eqref{eq:strip-disk-map},
    \[
        c_{\theta/2,1/2}=\cot\!\left(\frac{\pi\theta}{4}\right)=c_\theta,
    \]
    which gives the desired bounds.
\end{proof}

The following theorem gives explicit bounds for the moduli of continuity
of Daher's uniform homeomorphism for interpolation families
\cite{DaherFamilies}.
We state these bounds in terms of the moduli of the interior spaces.
These moduli, in turn, can be estimated from those of the boundary spaces by
Proposition~\ref{prop:profiles}.

\begin{theorem}\label{thm:comparison}
Let $(X_w)_{w\in\partial\mathbb S}$ be a strongly compatible optimal
family, and let $z_0,z_1\in\mathbb S$.
The Daher map $\phi_{z_0,z_1}:S_{X_{z_0}}\to S_{X_{z_1}}$ is a bijection with
inverse $\phi_{z_1,z_0}$ and satisfies, for $0\leq t\leq2$,
\begin{equation}\label{eq:comparison-forward}
 \omega_{\phi_{z_0,z_1}}(t)
 \leq \sup\bigl\{\varepsilon\in[0,2]:
 \delta_{X_{z_1}}(\varepsilon)\leq c_{z_0,z_1}\min\{t/2,\rho_{X_{z_0}}(t)\}\bigr\}.
\end{equation}
If $X_{z_0}$ and $X_{z_1}$ are uniformly convex, $\phi_{z_0,z_1}$ is a uniform
homeomorphism.
\end{theorem}

\begin{proof}
Fix $0\leq t\leq2$ and let $x,y\in S_{X_{z_0}}$ satisfy $\|x-y\|_{X_{z_0}}\leq t$.
Let $F=F_{z_0,x}$ and $G=F_{z_0,y}$. Choose
$\lambda\in S_{X_{z_0}^*}$ with $\lambda(y)=1$, and let $U$ be a
minimal function of $\lambda$ at $z_0$ for the dual family.
By Lemma~\ref{lem:coherence}, for every $z\in\mathbb S$,
\[
 \|U(z)\|_{X_z^*}=U(z)(G(z))=1,
 \qquad \|F(z)\|_{X_z}=\|G(z)\|_{X_z}=1.
\]
The analytic function $h(z)=U(z)(F(z))$
has modulus at most one. Put $u(z)=1-\operatorname{Re}h(z)$.

By Lemma~\ref{lem:norming-functional-moduli},
\[
 u(z_0)\leq2\rho_{X_{z_0}}(\|x-y\|_{X_{z_0}})\leq2\rho_{X_{z_0}}(t).
\]
Moreover,
\[
 u(z_0)=\operatorname{Re}\lambda(y-x)\leq\|x-y\|_{X_{z_0}}\leq t.
\]
Applying Lemma~\ref{lem:norming-functional-moduli} to $F(z_1)$, $G(z_1)$,
and $U(z_1)$, and
Lemma~\ref{lem:harnack-disk-strip} to the nonnegative harmonic function $u$,
we obtain
\[
 2\delta_{X_{z_1}}\!\left(\|\phi_{z_0,z_1}(x)-\phi_{z_0,z_1}(y)\|_{X_{z_1}}\right)
 \leq u(z_1)\leq c_{z_0,z_1}u(z_0)
 \leq c_{z_0,z_1}\min\{t,2\rho_{X_{z_0}}(t)\}.
\]
Thus $\|\phi_{z_0,z_1}(x)-\phi_{z_0,z_1}(y)\|_{X_{z_1}}$
belongs to the set in \eqref{eq:comparison-forward}, and taking the supremum over
all such $x,y$ proves the estimate. By Corollary~\ref{cor:daher-coherence},
$\phi_{z_0,z_1}$ is a bijection with inverse $\phi_{z_1,z_0}$.

Suppose $X_{z_1}$ is uniformly convex and fix $0<\varepsilon\leq2$.
Since $\delta_{X_{z_1}}(\varepsilon)>0$, we can choose $0<t\leq2$ such that
$c_{z_0,z_1}t/2<\delta_{X_{z_1}}(\varepsilon)$.
By monotonicity of $\delta_{X_{z_1}}$, every element of the set in
\eqref{eq:comparison-forward} is then less than $\varepsilon$,
so $\omega_{\phi_{z_0,z_1}}(t)\leq\varepsilon$.
This proves uniform continuity of $\phi_{z_0,z_1}$. Applying the same estimate with $z_0$ and $z_1$ interchanged proves uniform continuity of its inverse when $X_{z_0}$
is uniformly convex.
\end{proof}

\subsection{Special cases and consequences}

Suppose a strongly compatible family is equi-uniformly convex almost
everywhere on a measurable subset of the boundary of positive measure.
From Proposition~\ref{OptimalFamily}(i), the family is optimal. Also, this condition on
the boundary is sufficient for every interior space to be uniformly convex
(see \cite[Theorem~2.2]{Vignati}).
Theorem~\ref{thm:comparison} therefore gives a uniform homeomorphism
between the spheres of any two interior spaces. This recovers, in particular,
the finite-dimensional case of Daher's theorem \cite[Theorem~2.2]{DaherFamilies}.

Note that Theorem~\ref{thm:comparison} applies without a uniform smoothness
assumption. However, for $z_0,z_1\in\mathbb S$, if $X_{z_0}$ is uniformly smooth, then
$\rho_{X_{z_0}}(t)<t/2$ for sufficiently small $t>0$, so the smoothness
term gives the smaller bound in \eqref{eq:comparison-forward}.

We have the following more precise estimates when $X_{z_1}$ is Hilbertian.
In particular, we use \eqref{eq:hilbert-midpoint} in
Theorem~\ref{thm:harnack-sphere-homeomorphisms} and pass the resulting
estimate to ultraproducts in Theorem~\ref{thm:harnack-hilbertian-spheres}.
The estimate is then used to bound the modulus of continuity of the
embedding in Theorem~\ref{thm:subquotient-short-route}.

\begin{proposition}\label{prop:hilbert}
Let $(X_w)_{w\in\partial\mathbb S}$ be a strongly compatible optimal
family, and let $z_0,z_1\in\mathbb S$. Suppose that $X_{z_1}$ is Hilbertian
and put $\Phi=\phi_{z_0,z_1}$.
For $0\leq t\leq2$,
\[
 \omega_\Phi(t)\leq 2\sqrt{c_{z_0,z_1}\min\{t/2,\rho_{X_{z_0}}(t)\}},\qquad
 \omega_{\Phi^{-1}}(t)\leq
 \sup\bigl\{\varepsilon\in[0,2]:
 \delta_{X_{z_0}}(\varepsilon)\leq c_{z_0,z_1}t^2/4\bigr\}.
\]
Moreover, for all $x,y\in S_{X_{z_0}}$,
\begin{equation}\label{eq:hilbert-midpoint}
 \|\Phi(x)-\Phi(y)\|_{X_{z_1}}^2\leq4c_{z_0,z_1}
 \left(1-\left\|\frac{x+y}{2}\right\|_{X_{z_0}}^2\right).
\end{equation}
\end{proposition}

\begin{proof}
Fix $x,y\in S_{X_{z_0}}$ and let $F=F_{z_0,x}$ and $G=F_{z_0,y}$.
Choose $\lambda\in S_{X_{z_0}^*}$ with $\lambda(y)=1$, and let $U$ be a
minimal function of $\lambda$ at $z_0$ for the dual family.
By Lemma~\ref{lem:coherence}, for every $z\in\mathbb S$,
\[
 \|U(z)\|_{X_z^*}=U(z)(G(z))=1,
 \qquad \|F(z)\|_{X_z}=\|G(z)\|_{X_z}=1.
\]
Since $X_{z_1}$ is Hilbertian, there is $a\in X_{z_1}$ such that
$U(z_1)(v)=\langle v,a\rangle_{X_{z_1}}$ for every $v\in X_{z_1}$.
The equalities above with $z=z_1$ give
$\|a\|_{X_{z_1}}=\|G(z_1)\|_{X_{z_1}}=\langle G(z_1),a\rangle_{X_{z_1}}=1$.
Therefore
\[
 \|a-G(z_1)\|_{X_{z_1}}^2
 =\|a\|_{X_{z_1}}^2+\|G(z_1)\|_{X_{z_1}}^2
  -2\operatorname{Re}\langle G(z_1),a\rangle_{X_{z_1}}=0,
\]
so $a=G(z_1)$ and $U(z_1)(v)=\langle v,G(z_1)\rangle_{X_{z_1}}$.

Put $h(z)=U(z)(F(z))$, with $|h(z)|\leq1$, and
$u(z)=1-\operatorname{Re}h(z)$. Consequently,
\[
 2u(z_1)=2-2\operatorname{Re}\langle F(z_1),G(z_1)\rangle_{X_{z_1}}
 =\|F(z_1)-G(z_1)\|_{X_{z_1}}^2.
\]
By Lemma~\ref{lem:norming-functional-moduli},
\[
 2\delta_{X_{z_0}}(\|x-y\|_{X_{z_0}})
 \leq u(z_0)\leq2\rho_{X_{z_0}}(\|x-y\|_{X_{z_0}}).
\]
Also $u(z_0)=\operatorname{Re}\lambda(y-x)\leq\|x-y\|_{X_{z_0}}$.
Since $u$ is nonnegative and harmonic, applying Lemma~\ref{lem:harnack-disk-strip}
to $u$ and using
$u(z_1)=\|\Phi(x)-\Phi(y)\|_{X_{z_1}}^2/2$ gives
\[
 \frac4{c_{z_0,z_1}}\delta_{X_{z_0}}(\|x-y\|_{X_{z_0}})
 \leq \|\Phi(x)-\Phi(y)\|_{X_{z_1}}^2\leq4c_{z_0,z_1}\min\left\{\frac{\|x-y\|_{X_{z_0}}}{2},\rho_{X_{z_0}}(\|x-y\|_{X_{z_0}})\right\}.
\]
Taking the supremum over $x,y$ with $\|x-y\|_{X_{z_0}}\leq t$ and using
monotonicity of $\rho_{X_{z_0}}$ gives the forward estimate.
For the inverse estimate, the left inequality shows that
$\|\Phi(x)-\Phi(y)\|_{X_{z_1}}\leq t$ implies
$\delta_{X_{z_0}}(\|x-y\|_{X_{z_0}})\leq c_{z_0,z_1}t^2/4$.
Corollary~\ref{cor:daher-coherence} makes $\Phi$ bijective, so taking the
supremum over these pairs gives the stated bound for $\omega_{\Phi^{-1}}(t)$.

For \eqref{eq:hilbert-midpoint}, put $P=(F+G)/2$ and
$m=\|P(z_0)\|_{X_{z_0}}$. Choose $\nu\in S_{X_{z_0}^*}$ with
$\nu(P(z_0))=m$.
Let $V$ be a minimal function of $\nu$ at $z_0$ for the dual family.
Lemma~\ref{lem:coherence} gives $\|V(z)\|_{X_z^*}=1$ for every $z\in\mathbb S$.
Since $\|P(z)\|_{X_z}\leq1$, the analytic function $k(z)=V(z)(P(z))$
satisfies $|k(z)|\leq1$ and $k(z_0)=m$.
Thus $v(z)=1-\operatorname{Re}(k(z)^2)$ is nonnegative and harmonic.
Lemma~\ref{lem:harnack-disk-strip} and
$|k(z_1)|\leq\|P(z_1)\|_{X_{z_1}}$, together with
$\operatorname{Re}(k(z_1)^2)\leq|k(z_1)|^2$, give
\[
 1-\|P(z_1)\|_{X_{z_1}}^2
 \leq1-|k(z_1)|^2
 \leq v(z_1)\leq c_{z_0,z_1}v(z_0)=c_{z_0,z_1}(1-m^2).
\]
Since $P(z_1)=(\Phi(x)+\Phi(y))/2$ and
$\|\Phi(x)\|_{X_{z_1}}=\|\Phi(y)\|_{X_{z_1}}=1$, the parallelogram identity gives
\[
 \|P(z_1)\|_{X_{z_1}}^2
 +\frac{\|\Phi(x)-\Phi(y)\|_{X_{z_1}}^2}{4}=1.
\]
Combining this with the preceding bound proves \eqref{eq:hilbert-midpoint}.
\end{proof}

Combining Theorem~\ref{thm:comparison} with
Proposition~\ref{prop:power-geometry}(ii) gives H\"older estimates when the convexity
bound is of power type. The smoothness bound in
Proposition~\ref{prop:power-geometry}(iii) gives improved exponents under
the additional power-type smoothness hypothesis.

\begin{corollary}\label{cor:boundary-power}
Let $(X_w)_{w\in\partial\mathbb S}$ be a strongly compatible family.
Suppose that the spaces on $\mathbb S_1$ satisfy
\[
 \delta_{X_{1+iu}}(\varepsilon)\geq C_1\varepsilon^{a_1},
 \qquad 0\leq\varepsilon\leq2,
\]
for almost every $u\in\R$, with $C_1>0$ and $a_1\geq2$.
For $z_0,z_1\in\mathbb S$, put $\theta_j=\operatorname{Re}z_j$ for $j=0,1$. Then the map
$\Phi=\phi_{z_0,z_1}:S_{X_{z_0}}\to S_{X_{z_1}}$
is a bijection, and there is $A>0$ such that, for $0\leq t\leq2$,
\[
 \omega_\Phi(t)\leq A t^{\theta_1/a_1},
 \qquad
 \omega_{\Phi^{-1}}(t)\leq A t^{\theta_0/a_1}.
\]

If, in addition, $\rho_{X_{1+iu}}(\tau)\leq K_1\tau^{b_1}$ for
$\tau\geq0$ and almost every $u\in\R$, with $K_1>0$ and $1<b_1\leq2$,
then there is $B>0$ such that, for $0\leq t\leq2$,
\[
 \omega_\Phi(t)\leq B t^{\theta_1 b(\theta_0)/a_1},
 \qquad
 \omega_{\Phi^{-1}}(t)\leq B t^{\theta_0 b(\theta_1)/a_1},
\]
where $b(s)=(1-s+\frac{s}{b_1})^{-1}$ for $0<s<1$.
\end{corollary}

\begin{proof}
The right boundary family is equi-uniformly convex almost everywhere, so
Proposition~\ref{OptimalFamily}(i) gives optimality.
Proposition~\ref{prop:power-geometry}(ii) gives, for $0\leq\varepsilon\leq2$,
\[
 \delta_{X_{\theta+iv}}(\varepsilon)
 \geq C(\theta)\varepsilon^{a_1/\theta},
 \qquad C(\theta)=\theta C_1\,2^{-a_1(1-\theta)/\theta}.
\]
Theorem~\ref{thm:comparison} gives a bijection $\Phi$ and, since
$\min\{t/2,\rho_{X_{z_0}}(t)\}\leq t/2$,
\[
 \omega_\Phi(t)\leq
 \left(\frac{c_{z_0,z_1}}{2C(\operatorname{Re}z_1)}\right)^{\operatorname{Re}z_1/a_1}
 t^{\operatorname{Re}z_1/a_1}.
\]
The same bound with $z_0$ and $z_1$ interchanged applies to $\Phi^{-1}$.
Under the additional smoothness hypothesis,
Proposition~\ref{prop:power-geometry}(iii) applies with $b_0=K_0=1$,
since $\rho_E(t)\leq t$ for every Banach space $E$. It gives
$\rho_{X_{\theta+iv}}(t)\leq K(\theta)t^{b(\theta)}$, with
$K(\theta)=(b_1K_1)^{\theta b(\theta)/b_1}/b(\theta)$.
Using this bound in Theorem~\ref{thm:comparison} gives
\[
 \omega_\Phi(t)\leq
 \left(\frac{c_{z_0,z_1}K(\operatorname{Re}z_0)}{C(\operatorname{Re}z_1)}\right)^{\operatorname{Re}z_1/a_1}
 t^{\operatorname{Re}z_1\,b(\operatorname{Re}z_0)/a_1}.
\]
Interchanging $z_0$ and $z_1$ gives the corresponding bound for
$\omega_{\Phi^{-1}}(t)$.
\end{proof}

In particular, when $z_0=\theta$ and $z_1=\theta+iu$,
the map and its inverse have the same H\"older exponent.

When power-type convexity bounds hold on both boundary lines,
Proposition~\ref{prop:power-geometry}(i) and Theorem~\ref{thm:comparison}
give the forward and inverse exponents $\frac{1}{a(\theta_1)}$ and
$\frac{1}{a(\theta_0)}$ for $\phi_{z_0,z_1}$. With the additional power-type smoothness bounds in
Proposition~\ref{prop:power-geometry}(iii), these improve to
$\frac{b(\theta_0)}{a(\theta_1)}$ and
$\frac{b(\theta_1)}{a(\theta_0)}$.

\subsection{Sphere embeddings from minimal functions}

We next obtain an embedding by restricting minimal functions to a
subset of the boundary. Daher used a related argument to estimate the
modulus of convexity for interpolation couples \cite{Daher}.

\begin{lemma}\label{lem:boundary-trace}
Let $(X_w)_{w\in\partial\mathbb S}$ be a strongly compatible family.
Fix $z\in\mathbb S$ and a measurable set $A\subseteq\partial\mathbb S$
with $\mu_z(A)>0$. Suppose that there is a uniformly convex space $Y$
such that $X_w=Y$ for almost every $w\in A$.
Fix $1<q<\infty$ and put $\nu=\frac{\mu_z|_A}{\mu_z(A)}$. Then the map
\[
    R:S_{X_z}\longrightarrow S_{L_{q}(A,\nu;Y)},\qquad R(x)=(F_{z,x})_\partial|_A,
\]
is a uniform embedding and, for $0\leq t\leq2$,
\[
 \omega_R(t)\leq
 \sup\left\{\varepsilon\in[0,2]:\delta_{L_{q}(A,\nu;Y)}(\varepsilon)
             \leq\frac{\min\{t/2,\rho_{X_z}(t)\}}{\mu_z(A)}\right\},\quad
 \omega_{R^{-1}}(t)\leq 2^{1-\mu_z(A)}t^{\mu_z(A)} .
\]
\end{lemma}

\begin{proof}
The family is optimal by Proposition~\ref{OptimalFamily}(i). For $x\in S_{X_z}$,
$\|(F_{z,x})_\partial(w)\|_Y=1$ for almost every $w\in A$,
so $R(x)\in S_{L_{q}(A,\nu;Y)}$.

Fix $x,y\in S_{X_z}$ and let $F=F_{z,x}$ and $G=F_{z,y}$.
Applying Theorem~\ref{interpolationFamilies} with $p=1$ to $(F+G)/2$ gives
\[
\begin{aligned}
 1-\left\|\frac{x+y}{2}\right\|_{X_z}
 &\geq
 \int_A\left(1-\left\|\frac{R(x)(w)+R(y)(w)}{2}\right\|_Y\right)d\mu_z(w)\\
 &=\mu_z(A)\left(1-\int_A
 \left\|\frac{R(x)(w)+R(y)(w)}{2}\right\|_Y\,d\nu(w)\right)\\
 &\geq\mu_z(A)\left(1-\left\|\frac{R(x)+R(y)}{2}\right\|_{L_{q}(A,\nu;Y)}\right)\\
 &\geq\mu_z(A)\delta_{L_{q}(A,\nu;Y)}
 \bigl(\|R(x)-R(y)\|_{L_{q}(A,\nu;Y)}\bigr),
\end{aligned}
\]
where the inequality on the third line follows from
H\"older's inequality, since $\nu$ is a probability measure.
If $\lambda$ is a norming functional for $y$,
Lemma~\ref{lem:norming-functional-moduli} gives
\[
 1-\left\|\frac{x+y}{2}\right\|_{X_z}
 \leq\frac{1-\operatorname{Re}\lambda(x)}{2}
 \leq\rho_{X_z}(\|x-y\|_{X_z}).
\]
Combining the preceding inequalities and using
$1-\|\frac{x+y}{2}\|_{X_z}\leq\frac{\|x-y\|_{X_z}}{2}$,
we obtain, for $\|x-y\|_{X_z}\leq t$,
\[
 \delta_{L_{q}(A,\nu;Y)}
 \bigl(\|R(x)-R(y)\|_{L_{q}(A,\nu;Y)}\bigr)
 \leq\frac{\min\{t/2,\rho_{X_z}(t)\}}{\mu_z(A)}.
\]
Taking the supremum gives the estimate for $\omega_R(t)$.
Since $L_{q}(A,\nu;Y)$ is uniformly convex, this estimate gives
uniform continuity of $R$.

For the inverse estimate, fix $s>\|R(x)-R(y)\|_{L_{q}(A,\nu;Y)}$.
Let $\tau:\mathbb D\to\mathbb S$ be conformal and take
\[
 \varphi(w)=
 \begin{cases}
  -\log s,& \tau_\partial(w)\in A,\\
  -\log 2,& \tau_\partial(w)\notin A.
 \end{cases}
\]
With this $\varphi$ and $c=1$, \eqref{eq:outer-disk-representation}
defines an outer function $H$ on $\mathbb D$. Then, for $z\in\mathbb D$,
\[
\begin{aligned}
 \log|H(z)|
 &=\int_{\partial\mathbb D}
 \operatorname{Re}\!\left(\frac{w+z}{w-z}\right)\varphi(w)\,dm(w)
 =\int_{\partial\mathbb D}\frac{1-|z|^2}{|w-z|^2}\,\varphi(w)\,dm(w)\\
 &\leq \max\{-\log s,-\log 2\},
\end{aligned}
\]
so $|H(z)|\leq\max\{1/s,1/2\}$ and $H$ is bounded. Also, by
Definition~\ref{def:outer-function} and
uniqueness of the Poisson representation, $|H_\partial(w)|=e^{\varphi(w)}$
for a.e.\ $w\in\partial\mathbb D$. Thus
$h=H\circ\tau^{-1}$ is bounded and outer on $\mathbb S$, with
boundary modulus $\frac{1}{s}$ on $A$ and $\frac{1}{2}$ on
$\partial\mathbb S\setminus A$. By \eqref{eq:outer-strip-modulus},
\[
 \log|h(z)|=-\mu_z(A)\log s-(1-\mu_z(A))\log 2,
\]
and then $|h(z)|=s^{-\mu_z(A)}2^{\mu_z(A)-1}$. By
Lemma~\ref{lem:strip-hardy-correspondence}, $h(F-G)\in\mathcal A_{\mathbb S}^n$,
and applying Theorem~\ref{interpolationFamilies} with exponent $q$ to $h(F-G)$ gives
\[
\begin{aligned}
 |h(z)|^{q}\|x-y\|_{X_z}^{q}
 &\leq \int_{\partial\mathbb S}|h_\partial(w)|^{q}
        \|F_\partial(w)-G_\partial(w)\|_w^{q}\,d\mu_z(w)\\
 &\leq \frac{\mu_z(A)}{s^{q}}\|R(x)-R(y)\|_{L_{q}(A,\nu;Y)}^{q}
        +1-\mu_z(A)
 \leq 1,
\end{aligned}
\]
where the second inequality uses
$\|F_\partial(w)-G_\partial(w)\|_w\leq2$ for a.e.\ $w\in\partial\mathbb S\setminus A$.
Substituting the value of $|h(z)|$ gives us
$\|x-y\|_{X_z}\leq 2^{1-\mu_z(A)}s^{\mu_z(A)}$.
Letting $s$ tend to $\|R(x)-R(y)\|_{L_{q}(A,\nu;Y)}$ from above gives
\[
 \|x-y\|_{X_z}\leq 2^{1-\mu_z(A)}\|R(x)-R(y)\|_{L_{q}(A,\nu;Y)}^{\mu_z(A)}.
\]
Thus $R$ is injective. Taking the supremum over
$\|R(x)-R(y)\|_{L_{q}(A,\nu;Y)}\leq t$ gives the estimate for
$\omega_{R^{-1}}(t)$.
\end{proof}

\section{Interpolation of a family with its antiduals}
\label{sec:interpolation-with-antiduals}
\label{subsec:antidual-interpolation}

In this section we show that interpolating a family of
$n$-dimensional Banach spaces with its antiduals yields $\ell_2^n$ along
the middle line of the strip. We use this result in
Section~\ref{sec:hilbert-sphere-estimates} to extend the families defining
arcwise $\theta$-Euclidean spaces, so that both the original space and
$\ell_2^n$ occur at interior points. This allows us to apply the estimates
for Daher maps from Section~\ref{sec:main-results}.

For a complex Banach space $X$, its \emph{antidual} $\overline{X^\ast}$ is
the space of continuous antilinear functionals on $X$, equipped with
the usual operator norm. Let $X=(\mathbb{C}^n,N)$, where $N$ is a norm on $\mathbb{C}^n$. Define, for
$w,v\in\mathbb{C}^n$,
\[
    \langle w,v\rangle
    :=
    \sum_{i=1}^n w_i\overline{v_i},
\]
and, for each $w\in\mathbb{C}^n$,
$\overline{N}^{\ast}(w):=\sup\{|\langle w,v\rangle|:N(v)=1\}$.

\begin{lemma}\label{propAntidual}
    Let $X=(\mathbb{C}^n,N)$. Then the following hold.
    \begin{enumerate}
        \item[(i)] The map $v\mapsto\overline v$ is an isometric isomorphism from $(\mathbb C^n,\overline N)$ to $\overline X$, where $\overline N(v)=N(\overline v)$.
        \item[(ii)] The map $w\mapsto(v\mapsto\langle w,v\rangle)$ is an isometric isomorphism from $(\mathbb C^n,\overline N^\ast)$ to $\overline{X^\ast}$.
    \end{enumerate}
\end{lemma}

\begin{proof}
    (i) By definition, $\overline{X}$ is the space
    $(\overline{\mathbb{C}^n},N)$, where $\overline{\mathbb{C}^n}$ is the vector space
    $(\mathbb{C}^n,+,\cdot)$, with scalar multiplication given by
    $\lambda\cdot v=\overline{\lambda}v$ for
    $\lambda\in\mathbb C$ and $v\in\mathbb C^n$.
    For this map, $\overline{\lambda v}=\lambda\cdot\overline v$ and $\|\overline v\|_{\overline X}=N(\overline v)=\overline N(v)$. Every element of $\overline X$ has the form $\overline v$ for some $v\in\mathbb C^n$.

    (ii) Define $L:(\mathbb C^n,\overline N^\ast)\to\overline{X^\ast}$
    by $L(w)(v)=\langle w,v\rangle$.
    Each $L(w)$ is an antilinear functional and $L$ is a linear isometry, since, for every $w\in\mathbb{C}^n$,
    \[
        \|L(w)\|
        =
        \sup
        \left\{
            |L(w)(v)|:N(v)=1
        \right\}
        =
        \overline{N}^{\ast}(w).
    \]
    Since both spaces have dimension $n$, $L$ is surjective.
\end{proof}

\begin{lemma}\label{propBarBar}
    Let $(X_w)_{w\in\partial\mathbb S}$ be a compatible family
    and $(Y_w)_{w\in\partial\mathbb S}$ a family of norms on $\mathbb C^n$. Then:
    \begin{enumerate}
        \item[(i)] If $Y_w=\overline{X_{\overline w}}$ for every
        $w\in\partial\mathbb{S}$, then
        $Y_z=\overline{X_{\overline z}}$
        isometrically, for every $z\in\mathbb{S}$.

        \item[(ii)] If $Y_w=X_{1-w}$ for every
        $w\in\partial\mathbb{S}$, then
        $Y_z=X_{1-z}$
        isometrically, for every $z\in\mathbb{S}$.
    \end{enumerate}
\end{lemma}

\begin{proof}
    Fix $z\in\mathbb{S}$ and $v\in\mathbb{C}^n$.

    (i) For $F\in\mathcal{A}_{\mathbb{S}}^n$, define
    $G(\zeta)=\overline{F(\overline\zeta)}$, $\zeta\in\mathbb{S}$.
    By the formula for the Poisson kernels,
    \[
        P_j(z,-t)=P_j(\overline z,t),
        \qquad j=0,1.
    \]
    Thus, for every integrable $h$, changing
    variables $t\mapsto-t$ on each boundary line gives
    \[
        \int_{\partial\mathbb S}h(\overline w)\,d\mu_z(w)
        =\int_{\partial\mathbb S}h(w)\,d\mu_{\overline z}(w).
    \]
    One can then verify that $(Y_w)_{w\in\partial\mathbb S}$ is compatible.
    Notice that $G$ is analytic and has nontangential boundary values
    $G_\partial(w)=\overline{F_\partial(\overline w)}$.
    Using the Poisson representation
    of $F$, we also obtain
    \[
        \int_{\partial\mathbb S}G_\partial(w)\,d\mu_z(w)
        =\overline{\int_{\partial\mathbb S}F_\partial(w)\,d\mu_{\overline z}(w)}
        =\overline{F(\overline z)}=G(z).
    \]
    Thus $G\in\mathcal{A}_{\mathbb{S}}^n$.
    Changing variables, we obtain
    \[
        \int_{\partial\mathbb S}\|F_\partial(w)\|_{Y_w}\,d\mu_z(w)
        =\int_{\partial\mathbb S}\|G_\partial(w)\|_w\,d\mu_{\overline z}(w).
    \]
    The map $F\mapsto G$ is a bijection of
    $\mathcal{A}_{\mathbb{S}}^n$, and $F(z)=v$ if and only if
    $G(\overline z)=\overline v$.
    Taking infima and applying Theorem~\ref{interpolationFamilies}
    with $p=1$, we obtain
    $\|v\|_{Y_z}=\|\overline v\|_{\overline z}$, and hence, by
    Lemma~\ref{propAntidual}(i), $Y_z=\overline{X_{\overline z}}$
    isometrically.

    (ii) Define instead $G(\zeta)=F(1-\zeta)$,
    $\zeta\in\mathbb{S}$.
    In this case, the Poisson kernels satisfy
    \[
        P_j(z,-t)=P_{1-j}(1-z,t),
        \qquad j=0,1.
    \]
    The conclusion follows by the same argument as in (i).
\end{proof}

Interpolation of a complex Banach space with its antidual is studied by
Watbled \cite[Theorem~1]{Watbled2000}, who gives conditions ensuring that
the midpoint interpolation space is a Hilbert space. In
finite dimensions, with our identification of the antidual with $\mathbb{C}^n$, this gives $(X,\overline{X}^{\ast})_{1/2}=\ell_2^n$
isometrically. The following theorem extends this result to the case of interpolation of families.
\begin{theorem}\label{Thmell2}
    Let $(X_w)_{w\in\partial\mathbb S}$
    be a compatible family satisfying
    $X_{1+it}=\overline{X_{it}}^{\ast}$ for every $t\in\mathbb R$.
    Then the following hold.
    \begin{enumerate}[(i)]
        \item We have that
        $X_{1-\overline z}=\overline{X_z}^{\ast}$ for every $z\in\mathbb S$.
        \item In particular, for every $t\in\mathbb R$,
        $X_{\frac12+it}=\ell_2^n$.
    \end{enumerate}
    Both identities hold with equality of norms in the fixed coordinates
    of $\mathbb C^n$.
\end{theorem}

\begin{proof}
    (i) Fix $z\in\mathbb S$. Start with the compatible
    boundary family
    $\bigl(X_{it},\overline{X_{it}}^{\ast}\bigr)_{t\in\mathbb R}$.
    By the duality theorem \cite[Theorem~II]{CCRSW_finite}, the family
    $\bigl(X_{it}^{\ast},\overline{X_{it}}\bigr)_{t\in\mathbb R}$
    has interpolation space $X_z^{\ast}$ at $z$.
    Applying Lemma~\ref{propBarBar}(i), the family
    \begin{equation}\label{eq:antidual-transformed-family}
        \bigl(\overline{X_{-it}}^{\ast},X_{-it}\bigr)_{t\in\mathbb R}
    \end{equation}
    therefore has interpolation space $\overline{X_{\overline z}}^{\ast}$ at $z$.

    On the other hand, applying Lemma~\ref{propBarBar}(ii) to the initial
    family gives the same boundary family~\eqref{eq:antidual-transformed-family},
    with interpolation space $X_{1-z}$ at $z$. Consequently,
    \[
        X_{1-z}=\overline{X_{\overline z}}^{\ast}.
    \]
    Replacing $z$ by $\overline z$ proves (i).

    (ii) Fix $t\in\mathbb R$ and set $\xi=\frac12+it$.
    By (i), $X_\xi=\overline{X_\xi}^{\,\ast}$.
    Hence Lemma~\ref{propAntidual}(ii) gives, for every $v\in\mathbb C^n$,
    \[
        |v|_2^2=|\langle v,v\rangle|
        \leq\|v\|_{\overline{X_{\xi}}^{\,\ast}}
              \|v\|_{\xi}
        =\|v\|_{\xi}^2.
    \]
    Hence $\|u\|_{\xi}=1$ implies $|u|_2\leq1$.
    By the Cauchy--Schwarz inequality, for every such $u$, we have that
    \[
        |\langle v,u\rangle|
        \leq |v|_2\,|u|_2
        \leq |v|_2.
    \]
    Taking the supremum over these vectors, we obtain
    \[
        \|v\|_{\xi}
        =\sup_{\|u\|_{\xi}=1}|\langle v,u\rangle|
        \leq |v|_2.
    \]
    Thus $\|v\|_{\xi}=|v|_2$ for every
    $v\in\mathbb{C}^n$, proving (ii).
\end{proof}

\section{Bi-H\"older homeomorphisms and embeddings of spheres}
\label{sec:hilbert-sphere-estimates}
\label{subsec:holder-estimates}

We use the estimates for Daher maps from Section~\ref{sec:main-results} and
the antidual construction of Section~\ref{sec:interpolation-with-antiduals}
to obtain bi-H\"older homeomorphisms from the spheres of arcwise
$\theta$-Euclidean and arcwise $\theta$-Hilbertian spaces onto spheres of
Hilbert spaces. We then obtain bi-H\"older embeddings into spheres of
Hilbert spaces for subquotients of arcwise $\theta$-Hilbertian spaces
and, by Pisier's characterization, for uniformly curved spaces of power
type. Finally, we obtain a bi-H\"older homeomorphism
between the sphere of Ferenczi's space $\mathcal F_2$ and $S_{\ell_2}$.

\subsection[Arcwise theta-Euclidean spaces]{Arcwise \texorpdfstring{$\theta$}{θ}-Euclidean spaces}
\label{subsec:arcwise-euclidean-spaces}

We now recall a class of finite-dimensional Banach spaces introduced by
Pisier.

\begin{definition}[Pisier \cite{Pisier08}] \label{defArcwiseThetaEuclidean}
    Let $0<\theta<1$. A finite-dimensional Banach space $X$ is called
    \emph{$\theta$-Euclidean} if $X$ is isometric to the interpolation space
    at $0$ associated with a compatible family $(X_\zeta)_{\zeta\in\partial\mathbb D}$ of Banach spaces such that $X_\zeta$ is Hilbertian for every
    $\zeta$ in a measurable subset of $\partial\mathbb{D}$ of normalized
    Lebesgue measure at least $\theta$.

    If this holds with the specific arc
    \[
        J_\theta
        =
        \{e^{2\pi i t}:0<t<\theta\},
    \]
    then $X$ is called \emph{arcwise $\theta$-Euclidean}.
\end{definition}

The definition of an arcwise $\theta$-Euclidean space only requires
compatibility and our existence and reiteration results in
$\mathcal A_{\mathbb S}^n$ require strong compatibility. To solve this issue,
we use the technical Proposition~\ref{prop:strong-normalization}
in the appendix,
which allows us to see any arcwise $\theta$-Euclidean space as coming from
interpolation of a strongly compatible family with the Hilbertian boundary
spaces equal to $\ell_2^n$.

The next proposition extends this family to $\mathbb S^{(2)}$,
with $\ell_2^n$ along the middle line $\mathbb S_1$.

\begin{proposition}\label{prop:arcwise-extended-family}
        Let $(X_w)_{w\in\partial\mathbb S}$ be a strongly compatible
    family such that $X_{1+it}=\ell_2^n$ for every
    $t\in\mathbb R$. Set
    \[
        X_{2+it}=\overline{X_{it}}^{\,*},\qquad t\in\mathbb R.
    \]
    Then $(X_w)_{w\in\partial\mathbb S^{(2)}}$ is strongly compatible,
    and its interpolation spaces agree isometrically with the original
    spaces $X_z$ for every $z\in\mathbb S$, and with $\ell_2^n$ on
    the line $\mathbb S_1$.

    Moreover, for every $0<\theta<1$, every $n$-dimensional arcwise
    $\theta$-Euclidean space is isometric to $X_\theta$ for a family
    $(X_w)_{w\in\partial\mathbb S}$ satisfying these hypotheses.
\end{proposition}

\begin{proof}
    Let $0<c_0\leq C_0<\infty$ be comparison constants
    for $(X_w)_{w\in\partial\mathbb S}$.
    To check measurability of the antidual norms, let $D$ be a fixed
    countable dense subset of the Euclidean sphere. Then
    \[
        \|v\|_{\overline{X_{it}}^{\,*}}
        =\sup_{u\in D}
            \frac{|\langle v,u\rangle|}{\|u\|_{X_{it}}},
    \]
    which is measurable in $t$ for every fixed $v$. Moreover, the
    original comparison bounds imply
    \[
        C_0^{-1}|v|_2
        \leq\|v\|_{\overline{X_{it}}^{\,*}}
        \leq c_0^{-1}|v|_2
    \]
    for every $v$ and almost every $t$. Consequently, the family
    $(X_w)_{w\in\partial\mathbb S^{(2)}}$ is measurable and strongly compatible, with
    \[
        \min\{c_0,C_0^{-1}\}|v|_2
        \leq\|v\|_{X_w}\leq\max\{C_0,c_0^{-1}\}|v|_2,
        \qquad v\in\mathbb{C}^n,
    \]
    for almost every $w\in\partial\mathbb{S}^{(2)}$.

    Denote the interpolation spaces of the extended boundary
    family by $Y_z$.
    Apply Theorem~\ref{Thmell2}(ii) after rescaling the strip by
    $\zeta\mapsto2\zeta$. The two boundary families in the rescaled
    strip are $X_{2it}$ and $\overline{X_{2it}}^{\,*}$, so the
    interpolated spaces on the middle line satisfy
    \[
        Y_{1+ib}=\ell_2^n,\qquad b\in\mathbb{R},
    \]
    with equality of norms in the fixed coordinates of $\mathbb{C}^n$.

    The extended boundary family agrees with the original
    family on $\mathbb S_0$, and $Y_{1+it}=X_{1+it}=\ell_2^n$ for every
    $t\in\mathbb R$. By Lemma~\ref{lem:restriction-reiteration},
    applied after rescaling by $z\mapsto z/2$, we obtain
    $Y_z=X_z$ isometrically for every $z\in\mathbb S$.

        Finally, let $X$ be an $n$-dimensional arcwise
    $\theta$-Euclidean space. The map $\varphi_\theta$ from
    \eqref{eq:strip-disk-map} satisfies $\varphi_\theta(\theta)=0$,
    and its restriction to
    $\mathbb S_1$ maps onto the arc $J_\theta$.
    By Proposition~\ref{prop:strong-normalization} and the change of variables
    given by $\varphi_\theta$, there is a strongly compatible family
    $(X_w)_{w\in\partial\mathbb S}$ such that
    $X_{1+it}=\ell_2^n$ for every $t\in\mathbb R$ and
    \[
        |v|_2\leq\|v\|_{X_{it}}\leq\sqrt{2n}\,|v|_2,
        \qquad v\in\mathbb C^n,
    \]
    for almost every $t$. The interpolation space $X_\theta$
    is isometric to $X$.
\end{proof}

We now give explicit bounds for the moduli of convexity and
smoothness of arcwise $\theta$-Euclidean spaces.
The exponents agree with those of Cwikel--Reisner
\cite{CwikelReisner} for interpolation couples with a Hilbert endpoint.

\begin{proposition}\label{prop:harnack-arcwise-geometry}
    Let $X$ be an arcwise
    $\theta$-Euclidean space. Put
    $p=2/\theta$, and let $q$ be such that
    $\frac1p+\frac1q=1$. Then
    \[
        \delta_X(t)
        \geq\frac1p\left(\frac t2\right)^p,
        \quad 0\leq t\leq2,
        \quad\text{and}\quad
        \rho_X(t)\leq\frac{t^q}{q},\quad t\geq0.
    \]
\end{proposition}

\begin{proof}
By Proposition~\ref{prop:arcwise-extended-family}, we may identify
$X=X_\theta$ isometrically for a strongly compatible family on
$\mathbb S$ with right boundary $\ell_2^n$.
Apply Proposition~\ref{prop:power-geometry}(ii) with $C_1=1/8$ and
$a_1=2$. Since $p=2/\theta$, it gives
\[
 \delta_X(t)\geq\frac{\theta}{2}\left(\frac t2\right)^{2/\theta}
 =\frac1p\left(\frac t2\right)^p.
\]

Every Banach space $E$ satisfies $\rho_E(t)\leq t$, while
$\rho_{\ell_2^n}(t)\leq t^2/2$.
Proposition~\ref{prop:power-geometry}(iii) therefore applies with
$b_0=K_0=1$, $b_1=2$ and $K_1=1/2$.
Its parameters satisfy $b(\theta)=q$ and $K(\theta)=1/q$,
which gives the asserted smoothness estimate.
\end{proof}

We now obtain H\"older estimates for the Daher map between the sphere of an
arcwise $\theta$-Euclidean space and $S_{\ell_2^n}$, using the construction in
Proposition~\ref{prop:arcwise-extended-family}.

\begin{theorem}
\label{thm:harnack-sphere-homeomorphisms}
    Let $X$ be an $n$-dimensional arcwise $\theta$-Euclidean space.
    There exists a strongly compatible family
    $(X_w)_{w\in\partial\mathbb S^{(2)}}$ such that $X=X_\theta$ isometrically and
    $X_{2+it}=\overline{X_{it}}^{\,*}$ for every $t\in\mathbb R$.
    For any such family, the Daher map
    $\Phi=\phi_{\theta,1}:S_X\to S_{\ell_2^n}$
    is a bi-H\"older
    homeomorphism satisfying
    
    \begin{equation}\label{eq:harnack-homeomorphism-estimates}
        \omega_\Phi(t)\leq A_\theta t^{1/(2-\theta)},
        \qquad
        \omega_{\Phi^{-1}}(t)\leq B_\theta t^\theta,
    \end{equation}
    for $0\leq t\leq2$,
    and, for all $x,y\in S_X$,
    \begin{equation}\label{eq:harnack-homeomorphism-midpoint}
        |\Phi(x)-\Phi(y)|_2^2
        \leq4c_\theta
        \left(1-\left\|\frac{x+y}{2}\right\|_X^2\right),
    \end{equation}
    where
    \[
        c_\theta=\cot\!\left(\frac{\pi\theta}{4}\right),\qquad
        A_\theta=\sqrt{2(2-\theta)c_\theta},\qquad
        B_\theta=2\left(\frac{c_\theta}{2\theta}\right)^{\theta/2}.
    \]
\end{theorem}

\begin{proof}
Proposition~\ref{prop:arcwise-extended-family} gives such a family,
and we fix any family satisfying the stated conditions.
After rescaling, Theorem~\ref{Thmell2}(ii) gives
$X_{1+it}=\ell_2^n$ for every $t\in\R$, and
Proposition~\ref{OptimalFamily}(ii) gives optimality.
Also, Corollary~\ref{cor:daher-coherence} shows that
$\Phi$ is a bijection with inverse $\phi_{1,\theta}$.

The points $\theta$ and $1$ correspond to $\theta/2$ and $1/2$ in
$\mathbb S$, so
$c_{\theta/2,1/2}=\cot\left(\frac{\pi\theta}{4}\right)=c_\theta$.
Proposition~\ref{prop:hilbert} gives the estimate
\eqref{eq:harnack-homeomorphism-midpoint}, and its forward estimate,
combined with the smoothness bound from
Proposition~\ref{prop:harnack-arcwise-geometry}, gives
\[
 \omega_\Phi(r)\leq2\sqrt{c_\theta\rho_X(r)}
 \leq A_\theta r^{1/(2-\theta)}.
\]
For the inverse estimate, the convexity bound
shows that every $\varepsilon\in[0,2]$ with
$\delta_X(\varepsilon)\leq c_\theta r^2/4$ satisfies
\[
 \frac{\theta}{2}\left(\frac{\varepsilon}{2}\right)^{2/\theta}
 \leq \frac{c_\theta r^2}{4}.
\]
Hence $\varepsilon\leq B_\theta r^\theta$, and the supremum in
Proposition~\ref{prop:hilbert} gives the inverse bound.
Since $\Phi$ is bijective, it is a bi-H\"older homeomorphism.
\end{proof}

Let $X$ be an $n$-dimensional arcwise $\theta$-Euclidean space.
By Proposition~\ref{prop:arcwise-extended-family}, there is a strongly
compatible family $(X_w)_{w\in\partial\mathbb S}$ with $X_\theta=X$
isometrically and $X_{1+it}=\ell_2^n$ for every $t\in\mathbb R$.
By Lemma~\ref{lem:boundary-trace} with $q=2$, $A=\mathbb S_1$ and $Y=\ell_2^n$,
there is a uniform embedding $R:S_X\to S_H$, where
$H=L_2(\mathbb S_1,\frac{\mu_\theta|_{\mathbb S_1}}{\theta};\ell_2^n)$.
Using $\delta_H(\varepsilon)\geq\varepsilon^2/8$ and
Proposition~\ref{prop:harnack-arcwise-geometry}, we obtain, for $0\leq t\leq2$,
\[
 \omega_R(t)\leq 2\sqrt{\frac{2-\theta}{\theta}}\,t^{1/(2-\theta)},
 \qquad \omega_{R^{-1}}(t)\leq 2^{1-\theta}t^\theta.
\]
Since each $R(x)$ has
pointwise norm one almost everywhere on $\mathbb S_1$, $R(S_X)$
is a proper subset of $S_H$. Theorem~\ref{thm:harnack-sphere-homeomorphisms}
gives the same H\"older exponents and also ensures that the Daher map
is a homeomorphism from $S_X$ to the whole sphere $S_{\ell_2^n}$.

\begin{remark}\label{rem:mazur-comparison}
For $1<p<\infty$, we compare the known estimates for the Mazur map
\cite[Theorem~9.1]{BenyaminiLindenstrauss2000}
\[
    M_p:S_{\ell_p^n}\longrightarrow S_{\ell_2^n},\qquad
    M_p(x)=\bigl(\operatorname{sgn}(x_j)|x_j|^{p/2}\bigr)_{j=1}^n,
\]
with those of Theorem~\ref{thm:harnack-sphere-homeomorphisms}.

\emph{Case $1<p<2$:}
The identity $\ell_p^n=[\ell_1^n,\ell_2^n]_{2-2/p}$
and Theorem~\ref{thm:harnack-sphere-homeomorphisms}, applied with $\theta=2-2/p$, give
\[
    \omega_\Phi(t)\leq A_\theta t^{p/2},\qquad
    \omega_{\Phi^{-1}}(t)\leq B_\theta t^{\,2-2/p},
    \qquad 0\leq t\leq2.
\]
The Mazur map is $p/2$-H\"older and its inverse is Lipschitz.
The estimate for $\Phi$ matches the $p/2$ exponent of $M_p$, but the estimate for $\Phi^{-1}$ does not recover the Lipschitz bound for $M_p^{-1}$.

\emph{Case $2<p<\infty$:}
The identity $\ell_p^n=[\ell_\infty^n,\ell_2^n]_{2/p}$
and Theorem~\ref{thm:harnack-sphere-homeomorphisms}, applied with $\theta=2/p$, give
\[
    \omega_\Phi(t)\leq A_\theta t^{p/(2(p-1))},\qquad
    \omega_{\Phi^{-1}}(t)\leq B_\theta t^{2/p},
    \qquad 0\leq t\leq2.
\]
The Mazur map is Lipschitz and its inverse is $2/p$-H\"older.
The estimate for $\Phi^{-1}$ matches the $2/p$ exponent of $M_p^{-1}$, but the estimate for $\Phi$ does not recover the Lipschitz bound for $M_p$.

\end{remark}

\subsection{Arcwise \texorpdfstring{$\theta$}{θ}-Hilbertian spaces}
\label{subsec:arcwise-theta-hilbertian}

For a family $(X_i)_{i\in I}$ of Banach spaces and an ultrafilter
$\mathcal U$ on $I$, their ultraproduct is denoted by
$(X_i)_{\mathcal U}$. It is the quotient of the space of bounded
families $(x_i)_{i\in I}$, with $x_i\in X_i$, by the subspace of
families satisfying $\lim_{\mathcal U}\|x_i\|=0$. Its norm is
\[
    \bigl\|[x_i]_{\mathcal U}\bigr\|
    =\lim_{\mathcal U}\|x_i\|.
\]

\begin{definition}[Pisier \cite{Pisier08}]
\label{def:theta-hilbertian}
    Let $0<\theta<1$. A Banach space is called
    \emph{$\theta$-Hilbertian} (resp.\ \emph{arcwise $\theta$-Hilbertian})
    if it is isometric to an ultraproduct of finite-dimensional
    $\theta$-Euclidean (resp.\ arcwise $\theta$-Euclidean) spaces.
\end{definition}

The dimension-independent estimates of
Theorem~\ref{thm:harnack-sphere-homeomorphisms} pass to these ultraproducts.

\begin{theorem}\label{thm:harnack-hilbertian-spheres}
    Let $0<\theta<1$, and let $X$ be an arcwise
    $\theta$-Hilbertian space.
    Then there exist a Hilbert space $H$ and a bi-H\"older
    homeomorphism $\Phi:S_X\to S_H$ such that
    
    \begin{equation}\label{eq:harnack-hilbertian-inverse}
        \omega_\Phi(t)\leq A_\theta t^{1/(2-\theta)},
        \qquad
        \omega_{\Phi^{-1}}(t)\leq B_\theta t^\theta,
    \end{equation}
    for $0\leq t\leq2$,
    and, for all $x,y\in S_X$,
    \begin{equation}\label{eq:harnack-hilbertian-midpoint}
        \|\Phi(x)-\Phi(y)\|_H^2
        \leq4c_\theta
        \left(1-\left\|\frac{x+y}{2}\right\|_X^2\right),
    \end{equation}
    where $A_\theta$, $B_\theta$ and $c_\theta$ are the constants in
    Theorem~\ref{thm:harnack-sphere-homeomorphisms}.
\end{theorem}

\begin{proof}
    By definition, we may write $X=(X_i)_{\mathcal U}$, where each
    $X_i$ is an $n_i$-dimensional arcwise
    $\theta$-Euclidean space. By
    Theorem~\ref{thm:harnack-sphere-homeomorphisms}, there are
    Daher maps
    \[
        \Phi_i:S_{X_i}\to S_{\ell_2^{n_i}}
    \]
    satisfying \eqref{eq:harnack-homeomorphism-estimates} and
    \eqref{eq:harnack-homeomorphism-midpoint}, with the same constants
    for every $i$. Consider the Hilbert space
    $H=(\ell_2^{n_i})_{\mathcal U}$.

    Since every element of $S_X$ or $S_H$ has a representative
    consisting of unit vectors, define, for unit representatives,
    \[
        \Phi([x_i]_{\mathcal U})=[\Phi_i(x_i)]_{\mathcal U},
        \qquad
        \Psi([v_i]_{\mathcal U})=[\Phi_i^{-1}(v_i)]_{\mathcal U}.
    \]
    If $\lim_{\mathcal U}\|x_i-y_i\|_{X_i}=0$, then
    the first inequality in
    \eqref{eq:harnack-homeomorphism-estimates} gives
    \[
        \lim_{\mathcal U}|\Phi_i(x_i)-\Phi_i(y_i)|_2
        \leq A_\theta
        \left(\lim_{\mathcal U}\|x_i-y_i\|_{X_i}\right)^{1/(2-\theta)}
        =0.
    \]
    Thus $\Phi$ is independent of the chosen unit representatives.
    Similarly, the second inequality in
    \eqref{eq:harnack-homeomorphism-estimates} shows that $\Psi$ is
    independent of the chosen unit representatives. Thus both maps are
    well defined. Since
    $\Phi_i^{-1}\circ\Phi_i=\operatorname{Id}_{S_{X_i}}$ and
    $\Phi_i\circ\Phi_i^{-1}=\operatorname{Id}_{S_{\ell_2^{n_i}}}$
    for every $i$, we have
    \[
        \Psi\circ\Phi=\operatorname{Id}_{S_X},\qquad
        \Phi\circ\Psi=\operatorname{Id}_{S_H}.
    \]
    In particular, $\Phi$ is a bijection.

    For $x,y\in S_X$, the estimate for $\Phi_i$ gives
    \[
        \|\Phi(x)-\Phi(y)\|_H
        \leq A_\theta\|x-y\|_X^{1/(2-\theta)}.
    \]
    The estimate for $\Phi_i^{-1}$ and \eqref{eq:harnack-homeomorphism-midpoint} pass to the ultraproduct in the same way.
\end{proof}

\subsection[Subquotients of arcwise theta-Hilbertian spaces]{Subquotients of arcwise \texorpdfstring{$\theta$}{θ}-Hilbertian spaces}
\label{subsec:theta-hilbertian-subquotients}

We extend Theorem~\ref{thm:harnack-hilbertian-spheres} to
subquotients of arcwise $\theta$-Hilbertian spaces.

\begin{theorem}\label{thm:subquotient-short-route}
Let $0<\theta<1$, and let $X$ be isometric to a subquotient of an arcwise
$\theta$-Hilbertian space. There exist a Hilbert space $H$ and a
uniform embedding $J:S_X\to S_H$ such that
\begin{equation}\label{eq:subquotient-short-moduli}
    \omega_{J}(t)\leq\sqrt2 A_\theta\,t^{1/(2-\theta)},\qquad
    \omega_{J^{-1}}(t)\leq B_\theta t^\theta,
    \qquad 0\leq t\leq2,
\end{equation}
where $A_\theta$ and $B_\theta$ are the constants in
Theorem~\ref{thm:harnack-sphere-homeomorphisms}.
If $X$ is separable, $H$ may
be taken to be $\ell_2$.
\end{theorem}

\begin{proof}
We may identify $X$ isometrically with $Y/N$, where
$N\subseteq Y\subseteq Z$ are closed subspaces and $Z$ is arcwise
$\theta$-Hilbertian. Let $q:Y\to X$ be the quotient map.

By Theorem~\ref{thm:harnack-hilbertian-spheres}, there exist a Hilbert
space $H$ and a homeomorphism $\Phi:S_Z\to S_H$ satisfying
\eqref{eq:harnack-hilbertian-inverse} and
\eqref{eq:harnack-hilbertian-midpoint}.
Since the estimate for the modulus of convexity in
Proposition~\ref{prop:harnack-arcwise-geometry} does not depend upon
the dimension, it passes to the ultraproduct. Hence $Z$ is uniformly
convex, and then so is $Y$.
Since $Y$ is reflexive and strictly convex, every $u\in X$ has a
unique representative $s(u)\in Y$ satisfying
\[
    q(s(u))=u,\qquad \|s(u)\|_Y=\|u\|_X.
\]

The smoothness estimate in
Proposition~\ref{prop:harnack-arcwise-geometry} also passes to the
ultraproduct, giving $\rho_Z(t)\leq t^r/r$ for $t\geq0$, where
$r=2/(2-\theta)$. For $a,b\in S_X$ and $t\geq0$, contractivity of
$q$ gives
\[
\begin{aligned}
    \frac{\|a+tb\|_X+\|a-tb\|_X}{2}
    &=\frac{\|q(s(a)+t s(b))\|_X+\|q(s(a)-t s(b))\|_X}{2}\\
    &\leq\frac{\|s(a)+t s(b)\|_Z+\|s(a)-t s(b)\|_Z}{2}\\
    &\leq1+\rho_Z(t)\leq1+\frac{t^r}{r}.
\end{aligned}
\]
Taking the supremum over $a,b\in S_X$ yields
$\rho_X(t)\leq t^r/r$.

For each $u\in S_X$, we have $s(u)\in S_Y\subseteq S_Z$, so we may
define $J(u)=\Phi(s(u))$.
For $u,v\in S_X$, contractivity of $q$ gives
\[
    \left\|\frac{u+v}{2}\right\|_X
    =\left\|q\left(\frac{s(u)+s(v)}{2}\right)\right\|_X
    \leq\left\|\frac{s(u)+s(v)}{2}\right\|_Z.
\]
Applying \eqref{eq:harnack-hilbertian-midpoint} to $s(u),s(v)$ gives
\begin{equation}\label{eq:subquotient-short-midpoint}
    \|J(u)-J(v)\|_H^2
    \leq4c_\theta
    \left(1-\left\|\frac{u+v}{2}\right\|_X^2\right).
\end{equation}
Likewise,
\eqref{eq:harnack-hilbertian-inverse} gives
\[
    \|u-v\|_X
    \leq\|s(u)-s(v)\|_Z
    \leq B_\theta\|J(u)-J(v)\|_H^\theta,
\]
which proves the second estimate in \eqref{eq:subquotient-short-moduli}.
Finally, choose a norming functional
$f_u\in S_{X^*}$ for $u$. Since $\|(u+v)/2\|_X\leq1$,
Lemma~\ref{lem:norming-functional-moduli} gives
\[
\begin{aligned}
    1-\left\|\frac{u+v}{2}\right\|_X^2
    &\leq2\left(1-\left\|\frac{u+v}{2}\right\|_X\right)\\
    &\leq1-\operatorname{Re}f_u(v)
    \leq2\rho_X(\|u-v\|_X)\leq\frac{2}{r}\|u-v\|_X^r.
\end{aligned}
\]
Combining this with \eqref{eq:subquotient-short-midpoint} yields
\[
    \|J(u)-J(v)\|_H^2
    \leq\frac{8c_\theta}{r}\|u-v\|_X^r
    =2A_\theta^2\|u-v\|_X^{2/(2-\theta)}.
\]
Taking square roots proves
the first estimate in \eqref{eq:subquotient-short-moduli}.
Hence $J$ is a uniform embedding.
If $X$ is separable, so is the closed linear span of $J(S_X)$,
which embeds linearly isometrically into $\ell_2$.
\end{proof}

Pisier proved that every $\theta$-Hilbertian space is
isometric to a subquotient of an arcwise $\theta$-Hilbertian space with
the same $\theta$ \cite[Theorem~7.1]{Pisier08}. Since a subquotient of a
subquotient is again a subquotient, Theorem~\ref{thm:subquotient-short-route}
then gives the same bounds for spaces isometric to subquotients of
$\theta$-Hilbertian spaces.

\subsection{Uniformly curved spaces of power type}
\label{subsec:uniform-curvature-power-type}

The following characterization by Pisier allows us to apply the preceding
subquotient theorem to uniformly curved spaces of power type.

\begin{theorem}[Pisier, {\cite{Pisier08}}]
\label{thm:pisier-delta-characterization}
    Let $X$ be a Banach space. The following are equivalent:
    \begin{enumerate}
        \item $X$ is uniformly curved of power type $\alpha$ for some $\alpha>0$.
        \item $X$ is isomorphic to a subquotient of a
        $\theta$-Hilbertian space for some $0<\theta<1$.
        \item $X$ is isomorphic to a subquotient of an arcwise
        $\theta$-Hilbertian space for some $0<\theta<1$.
    \end{enumerate}
    More precisely, if $X$ is uniformly curved of power type $\alpha$, then it
    is isomorphic to a subquotient of an arcwise
    $\theta$-Hilbertian space for every
    $0<\theta<\min\{\alpha,1\}$.
\end{theorem}

We now combine Theorem~\ref{thm:subquotient-short-route} with Pisier's
characterization in Theorem~\ref{thm:pisier-delta-characterization} to
obtain the following consequence.

\begin{corollary}\label{cor:delta-sphere-embedding}
    Let $X$ be a Banach space that is uniformly curved of power type $\alpha$.
    For every $0<\theta<\min\{\alpha,1\}$, there exist constants
    $A,B>0$, a Hilbert space $H$, and a uniform embedding
    $F:S_X\to S_H$ such that
    \[
        \omega_F(t)\leq A t^{1/(2-\theta)},\qquad
        \omega_{F^{-1}}(t)\leq B t^\theta,
        \qquad 0\leq t\leq2.
    \]
    If $X$ is separable, $H$ may be taken to be $\ell_2$.
\end{corollary}

\begin{proof}
By the last assertion of
Theorem~\ref{thm:pisier-delta-characterization}, there is an isomorphism $T:X\to Q$,
where $Q$ is a subquotient of an arcwise
$\theta$-Hilbertian space.
Since the radial map $x\mapsto Tx/\|Tx\|_Q$ is a
bi-Lipschitz homeomorphism from $S_X$ onto $S_Q$, composing it with the
embedding given by Theorem~\ref{thm:subquotient-short-route} gives the
desired H\"older estimates.
\end{proof}

\begin{question*}[Problem~2.3 of Pisier {\cite{Pisier08}}]
    Is every uniformly curved Banach space
    uniformly curved of power type $\alpha$ for some $\alpha>0$?
\end{question*}

\begin{remark}\label{rem:metric-obstruction-power-type-curvature}
    Corollary~\ref{cor:delta-sphere-embedding} gives a criterion for
    detecting failure of uniform curvature of power type. For a Banach space
    $X$, suppose that, for no $0<\theta<1$, there exists a
    uniform embedding $F:S_X\to S_H$ into the sphere of a Hilbert space satisfying
    both estimates for
    some constants $A,B>0$. Then $X$ is not uniformly curved of power type $\alpha$ for
    any $\alpha>0$. If $X$ is also uniformly curved, it
    would give a negative answer to the question.
\end{remark}

Notice that the example of Cheng and Wang \cite{ChengWang2026} is not uniformly curved,
since it admits coarse embeddings of a sequence of expanders with uniform
control.
In view of Corollary~\ref{cor:delta-sphere-embedding}, it is natural to ask
whether the power-type assumption can be dropped.

\begin{question*}
    Does the sphere of every uniformly curved Banach space admit a
    uniform embedding into a Hilbert space?
\end{question*}

\subsection{Ferenczi's interpolation spaces}
\label{subsec:ferenczi-spaces}

We recall the interpolation framework introduced by
Ferenczi \cite{Ferenczi}.

Let $\mathcal X$ denote the class of Banach spaces obtained as completions
of $c_{00}$ with respect to norms for which the canonical basis
$(e_n)_{n\geq 1}$ is normalized and bimonotone.
Here, bimonotonicity means that, for every
$x=\sum_k x_ke_k\in c_{00}$ and every $1\leq a\leq b$,
\[
    \left\|\sum_{k=a}^{b}x_ke_k\right\|_X\leq\|x\|_X.
\]
Thus $|x|_\infty\leq\|x\|_X\leq|x|_1$ for every
$x\in c_{00}$.

Let $(X_w)_{w\in\partial\mathbb S}$ be a family in
$\mathcal X$ such that $w\mapsto\|x\|_w$ is measurable for every
$x\in c_{00}$. Fix $0<\theta<1$ and put
$X_w^n=(E_n,\|\cdot\|_w|_{E_n})$. The preceding bounds give
\[
    \frac{1}{\sqrt{n}}|x|_2
    \leq
    \|x\|_w
    \leq
    \sqrt{n}|x|_2,
    \qquad
    x\in E_n,\quad w\in\partial\mathbb{S}.
\]
Hence $(X_w^n)_{w\in\partial\mathbb S}$ is strongly
compatible. By Theorem~\ref{interpolationFamilies}, it defines an
interpolation space $X_\theta^n=(E_n,\|\cdot\|_\theta^{(n)})$.

The norms $\|\cdot\|_\theta^{(n)}$ are compatible with the natural
inclusions of the spaces $E_n$. More precisely, if $n\leq m$ and
$x\in E_n$, then
\[
    \|x\|_\theta^{(n)}
    =
    \|x\|_\theta^{(m)}.
\]
Indeed, the inclusion $E_n\hookrightarrow E_m$
sends $\mathcal A_{\mathbb S}^n$ into $\mathcal A_{\mathbb S}^m$
and preserves boundary norms, giving
$\|x\|_\theta^{(m)}\leq\|x\|_\theta^{(n)}$.
Conversely, bimonotonicity makes $\pi_n:X_w^m\to X_w^n$
contractive for every $w\in\partial\mathbb S$. Applying $\pi_n$
to functions $F\in\mathcal A_{\mathbb S}^m$ satisfying $F(\theta)=x$ gives
$\|x\|_\theta^{(n)}\leq\|x\|_\theta^{(m)}$.

We may therefore define a norm on $c_{00}$ by
$\|x\|_\theta=\|x\|_\theta^{(n)}$ whenever $x\in E_n$.

\begin{definition} \label{defIntInf}
    The interpolation space of the family
    $(X_w)_{w\in\partial\mathbb S}$ in $\mathcal X$
    at $\theta$ is the completion of
    $(c_{00},\|\cdot\|_\theta)$. Equivalently, it is the completion of
    $\bigcup_{n=1}^{\infty}X_\theta^n$.
\end{definition}

Nonzero vectors $x_1,\ldots,x_k\in c_{00}$ are called \emph{successive}
if $\max\operatorname{supp}x_j<\min\operatorname{supp}x_{j+1}$ for
$1\leq j<k$. Set $f(k)=\log_2(k+1)$. A space $Z\in\mathcal X$
satisfies a \emph{lower $f$-estimate} if
\[
    \frac{1}{f(k)}\sum_{j=1}^k\|x_j\|_Z
    \leq\left\|\sum_{j=1}^k x_j\right\|_Z
\]
for every $k\in\mathbb N$ and every successive sequence
$x_1,\ldots,x_k\in c_{00}$.

\begin{definition}[Ferenczi \cite{Ferenczi}]\label{def:ferenczi-class}
    Fix $0<\theta<1$ and $1<p<\infty$. We denote by
    $\mathcal X_{\theta,p}$ the class of
    interpolation spaces at $\theta$, in the sense of
    Definition~\ref{defIntInf}, associated with measurable families
    $(X_w)_{w\in\partial\mathbb S}$ in $\mathcal X$ such that
    $X_{1+it}=\ell_p$ and $X_{it}$ satisfies a lower $f$-estimate
    for every $t\in\mathbb R$.
\end{definition}

For $X\in\mathcal X_{\theta,2}$, we obtain a bi-H\"older homeomorphism
between $S_X$ and $S_{\ell_2}$ using the
antidual extension from Proposition~\ref{prop:arcwise-extended-family}. For $X\in\mathcal X_{\theta,p}$, we obtain a bi-H\"older
embedding of $S_X$ into the sphere of an $L_p$ space.

For $0<\theta<1$ and $X\in\mathcal X_{\theta,p}$ with $1<p<\infty$, write
$X^n=(E_n,\|\cdot\|_X|_{E_n})$.

\begin{theorem}\label{SF2UHSl2}
    Let $0<\theta<1$ and $X\in\mathcal X_{\theta,2}$.
    There exists a bi-H\"older homeomorphism
    $\phi:S_{X}\longrightarrow S_{\ell_2}$ such that
    
    \[
        \omega_\phi(t)\leq A_\theta t^{1/(2-\theta)},
        \qquad
        \omega_{\phi^{-1}}(t)\leq B_\theta t^\theta,
    \]
    for $0\leq t\leq2$,
    where $A_\theta$ and $B_\theta$ are the constants in
    Theorem~\ref{thm:harnack-sphere-homeomorphisms}.
\end{theorem}

\begin{proof}
    Choose a boundary family $(X_w)_{w\in\partial\mathbb S}$
    whose interpolation space at $\theta$ is $X$.
    For each $n\in\mathbb N$, let
    $X_w^n=(E_n,\|\cdot\|_w|_{E_n})$
    be its restriction to $E_n$.
    Proposition~\ref{prop:arcwise-extended-family} extends
    this family to $\mathbb S^{(2)}$ by setting
    \[
        X_{2+it}^n=\overline{X_{it}^n}^{\,*},\qquad t\in\mathbb R.
    \]
    The extended boundary family is strongly compatible, with
    $X_\theta^n=X^n$ and $X_{1+it}^n=\ell_2^n$
    isometrically for every $t\in\mathbb R$.

    For $x\in S_{X^n}$, let $F_{\theta,x}^n$ denote
    the minimal function for the family
    $(X_w^n)_{w\in\partial\mathbb S^{(2)}}$.
    Since the spaces $X^n$ are arcwise $\theta$-Euclidean,
    by Theorem~\ref{thm:harnack-sphere-homeomorphisms}, the Daher maps
    \[
        \phi_n:S_{X^n}\longrightarrow S_{\ell_2^n},
        \qquad
        \phi_n(x)=F_{\theta,x}^n(1),
    \]
    are bi-H\"older homeomorphisms satisfying the asserted estimates,
    with constants independent of $n$. It remains to show that
    $\phi_m|_{S_{X^n}}=\phi_n$ whenever $n\leq m$.

    Fix $n\leq m$. By bimonotonicity, the coordinate projection
    $\pi_n:X_{it}^m\to X_{it}^n$ is contractive. Since the original
    norms agree on $E_n$, this projection maps the unit ball of
    $X_{it}^m$ onto the unit ball of $X_{it}^n$. Consequently,
    for $y\in E_n$,
    \[
        \|y\|_{\overline{X_{it}^m}^{\,*}}
        =\sup_{\|u\|_{X_{it}^m}\leq1}
          \left|\sum_{j=1}^n y_j\overline{u_j}\right|
        =\sup_{\|v\|_{X_{it}^n}\leq1}
          \left|\sum_{j=1}^n y_j\overline{v_j}\right|
        =\|y\|_{\overline{X_{it}^n}^{\,*}}.
    \]
    Thus the boundary norms on $\mathbb S^{(2)}$ agree on $E_n$.

    Let $x\in S_{X^n}\subseteq S_{X^m}$.
    Viewed as an $E_m$-valued function, $F_{\theta,x}^n$ belongs to
    $\mathcal A_{\mathbb S^{(2)}}^m$, takes the value $x$ at
    $\theta$, and has boundary norm one almost everywhere for the
    $m$-dimensional family. It is therefore a minimal function
    for that family.
    Proposition~\ref{OptimalFamily}(ii), applied after
    rescaling, gives us that the family is optimal, so
    \[
        F_{\theta,x}^m=F_{\theta,x}^n,
        \qquad\text{hence}\qquad
        \phi_m(x)=\phi_n(x).
    \]

Define $\phi_0:\bigcup_n S_{X^n}\to\bigcup_n S_{\ell_2^n}$ by
$\phi_0(x)=\phi_n(x)$ for $x\in S_{X^n}$. The equality above makes
$\phi_0$ well defined. It is a bijection, with
$\phi_0^{-1}(y)=\phi_n^{-1}(y)$ for $y\in S_{\ell_2^n}$.
Any two points in either union lie in a common finite-dimensional sphere,
so $\phi_0$ and $\phi_0^{-1}$ satisfy the H\"older estimates of Theorem~\ref{thm:harnack-sphere-homeomorphisms}.
Since the unions are dense in $S_X$ and
$S_{\ell_2}$, respectively, these maps extend to the full spheres with
the same estimates. The extensions are inverses by continuity, giving
the asserted homeomorphism $\phi$.
\end{proof}

\begin{remark}\label{rem:lower-f-estimate-unused}
Although Theorem~\ref{SF2UHSl2} is stated for
$X\in\mathcal X_{\theta,2}$, its proof does not use the lower
$f$-estimate assumption on the spaces $X_{it}$.
The same argument applies to the interpolation space at $\theta$ of
any measurable family $(X_w)_{w\in\partial\mathbb S}$ in $\mathcal X$
with $X_{1+it}=\ell_2$ for every $t\in\mathbb R$.
\end{remark}

Every $X\in\mathcal X_{\theta,2}$ embeds linearly
and isometrically into the arcwise $\theta$-Hilbertian space
$(X^n)_{\mathcal U}$ via $x\mapsto[\pi_nx]_{\mathcal U}$, where
$\mathcal U$ is a free ultrafilter on $\mathbb N$, since each $X^n$
is arcwise $\theta$-Euclidean and $\pi_nx\to x$ in $X$.
Restricting the homeomorphism of
Theorem~\ref{thm:harnack-hilbertian-spheres} to this copy of $S_X$
already gives a uniform embedding into the sphere of a Hilbert space with the
same H\"older estimates as in Theorem~\ref{SF2UHSl2}, but the latter
also gives surjectivity onto $S_{\ell_2}$.

Fix $0<\theta<1$, and let $\mathcal F_2$ denote Ferenczi's uniformly
convex hereditarily indecomposable space constructed at $\theta$ with
right boundary $\ell_2$ \cite{Ferenczi}.
Then $\mathcal F_2\in\mathcal X_{\theta,2}$. Theorem~\ref{SF2UHSl2} therefore gives a bi-H\"older homeomorphism
$\phi:S_{\mathcal F_2}\to S_{\ell_2}$ with the corresponding estimates.

\begingroup
\setlength{\emergencystretch}{2em}
For an infinite-dimensional Banach space $X$ with an unconditional basis,
Odell--Schlumprecht \cite{OdellSchlumprecht1994} showed that its sphere
is uniformly homeomorphic to $S_{\ell_2}$ precisely when $X$ does not contain
$\ell_\infty^n$ uniformly, and Chaatit \cite{Chaatit1995} extended this
classification to separable Banach lattices.
Since $\mathcal F_2$ is uniformly convex, it does not contain
$\ell_\infty^n$ uniformly, and its hereditary indecomposability implies that it
contains no unconditional basic sequence. Thus Theorem~\ref{SF2UHSl2} gives a
bi-H\"older homeomorphism of $S_{\mathcal F_2}$ with $S_{\ell_2}$ in a
case the earlier theorems do not cover.
\par
\endgroup

\begin{remark}
It follows from the construction of $\phi$ in the proof of
Theorem~\ref{SF2UHSl2} that $\mathcal F_2$, viewed as a real Banach space,
has Property (H) of Kasparov and Yu
\cite{KasparovYu2012}.
\end{remark}

For $1<p<\infty$, let $\mathcal F_p$ denote Ferenczi's
space constructed at $\theta$ with right boundary $\ell_p$ \cite{Ferenczi},
so that $\mathcal F_p\in\mathcal X_{\theta,p}$.
For $\mathcal F_p$ with $p\ne 2$, the antidual construction
used in Theorem~\ref{SF2UHSl2} is unavailable. However, we can still obtain
an embedding into the sphere of an $L_p$ space.

\begin{proposition}\label{prop:ferenczi-boundary-embedding}
Let $0<\theta<1$, $1<p<\infty$, and $X\in\mathcal X_{\theta,p}$.
There is a bi-H\"older embedding $R$ of $S_X$ into the sphere of an $L_p$-space such that,
for $0\leq t\leq2$,
\[
 \omega_R(t)\leq C_{p,\theta}\:t^{\Bigl(\max\{p,2\}\left(1-\theta+\frac{\theta}{\min\{p,2\}}\right)\Bigr)^{-1}},
 \qquad \omega_{R^{-1}}(t)\leq 2^{1-\theta}t^\theta.
\]
\end{proposition}

\begin{proof}
Choose a boundary family $(X_w)_{w\in\partial\mathbb S}$ for $X$ as in
the definition of $\mathcal X_{\theta,p}$. For each $n$, apply
Lemma~\ref{lem:boundary-trace} to $(X_w^n)_{w\in\partial\mathbb S}$ with
$q=p$, $A=\mathbb S_1$, $\nu=\frac{\mu_\theta|_A}{\theta}$,
$z=\theta$, and $Y=\ell_p^n$, and denote the resulting uniform embedding by
$R_n:S_{X^n}\to S_{L_p(A,\nu;\ell_p^n)}$.

Fix $n\leq m$ and $x\in S_{X^n}$, and let $F_{\theta,x}^n$ be the
minimal function of $x$ at $\theta$ for $(X_w^n)_{w\in\partial\mathbb S}$.
Since the boundary norms agree on $E_n$,
\[
 \bigl\|(F_{\theta,x}^n)_\partial(w)\bigr\|_{X_w^m}
 =\bigl\|(F_{\theta,x}^n)_\partial(w)\bigr\|_{X_w^n}
 =1
 \qquad\text{for a.e. }w\in\partial\mathbb S.
\] Since $\|x\|_{X^m}=\|x\|_{X^n}=1$, $F_{\theta,x}^n$ is minimal for $(X_w^m)_{w\in\partial\mathbb S}$. By Proposition~\ref{OptimalFamily}(i), the minimal
function is unique, so $R_m(x)=R_n(x)$.
We identify $L_p(A,\nu;\ell_p^n)$ with its canonical subspace of
$L_p(A,\nu;\ell_p)$.

Now fix $n$ and $x,y\in S_{X^n}$.
By H\"older's inequality and Theorem~\ref{interpolationFamilies} with $p=1$
applied to $(F_{\theta,x}^n+F_{\theta,y}^n)/2$,
\begin{equation}\label{eq:ferenczi-trace-midpoint}
\begin{aligned}
 \delta_{L_p(A,\nu;\ell_p)}\bigl(\|R_n(x)-R_n(y)\|_{L_p(A,\nu;\ell_p)}\bigr)
 &\leq \int_A\left(1-\left\|\frac{R_n(x)(w)+R_n(y)(w)}2\right\|_{\ell_p^n}\right)d\nu(w)\\
 &\leq \frac1\theta\left(1-\left\|\frac{x+y}{2}\right\|_{X^n}\right)
 \leq \frac1\theta\rho_{X^n}(\|x-y\|_{X^n}),
\end{aligned}
\end{equation}
where in the last inequality we used that, if $\lambda$ is a norming
functional for $y$, then by Lemma~\ref{lem:norming-functional-moduli}
\[
 1-\left\|\frac{x+y}{2}\right\|_{X^n}
 \leq\frac{1-\operatorname{Re}\lambda(x)}{2}
 \leq\rho_{X^n}(\|x-y\|_{X^n}).
\]
On the right boundary, $\rho_{\ell_p^n}(t)\leq K_p t^{\min\{p,2\}}$
with $K_p$ independent of $n$ \cite[Lemma~B.1]{DonahueEtAl1994}.
On the left boundary, we just use $\rho_{X_{is}^n}(t)\leq t$ for every $s\in\mathbb R$. By
Proposition~\ref{prop:power-geometry}(iii),
$\rho_{X^n}(t)\leq K_{p,\theta}t^{b(\theta)}$, where
$b(\theta)=(1-\theta+\frac{\theta}{\min\{p,2\}})^{-1}$.
Since
$\delta_{L_p(A,\nu;\ell_p)}(t)\geq D_p t^{\max\{p,2\}}$ for
$0\leq t\leq2$ \cite[p.~63]{LindenstraussTzafriri1979},
\eqref{eq:ferenczi-trace-midpoint} gives the first estimate.

For the inverse estimate, Lemma~\ref{lem:boundary-trace} gives
\[
 \|x-y\|_{X^n}
 \leq 2^{1-\theta}\|R_n(x)-R_n(y)\|_{L_p(A,\nu;\ell_p)}^\theta.
\]
Since $R_m|_{S_{X^n}}=R_n$ for $m\geq n$ and both H\"older estimates
are uniform in $n$, the maps $R_n$ extend by density, as in the proof
of Theorem~\ref{SF2UHSl2}, to a bi-H\"older embedding
$R:S_X\to S_{L_p(A,\nu;\ell_p)}$ with the same estimates.
\end{proof}

For $p=2$, the exponents in
Proposition~\ref{prop:ferenczi-boundary-embedding} are $1/(2-\theta)$
and $\theta$, the same as in Theorem~\ref{SF2UHSl2}, where we
have the stronger result that the Daher map is surjective onto $S_{\ell_2}$.

For any $1<p<\infty$, composing the embedding of
Proposition~\ref{prop:ferenczi-boundary-embedding} with the Mazur map
gives a bi-H\"older embedding into $S_{\ell_2}$ with exponents
\[
    \frac{\min\{1,p/2\}}
    {\max\{p,2\}\bigl(1-\theta+\theta/\min\{p,2\}\bigr)}
    \qquad\text{and}\qquad
    \theta\min\{1,2/p\}.
\]
Moreover, for $u,v\in S_{\ell_p^n}$, it is possible to show that
the Mazur map satisfies the estimate
\begin{equation}\label{eq:mazur-midpoint-estimate}
    \|M_p(u)-M_p(v)\|_{\ell_2^n}^2
    \leq c_p\left(1-\left\|\frac{u+v}{2}\right\|_{\ell_p^n}\right),
\end{equation}
with $c_p$ independent of $n$. Using \eqref{eq:mazur-midpoint-estimate},
we can improve the first exponent to
\[
    \frac{1}{2\bigl(1-\theta+\theta/\min\{p,2\}\bigr)}.
\]

For $X\in\mathcal X_{\theta,p}$, another route to a bi-H\"older embedding of $S_X$ into $S_{\ell_2}$ is through Pisier's
characterization, since one can show that
$X$ is uniformly curved of power type $\alpha$, with
\[
 \alpha=\theta\min\left\{\frac{2}{p},\,2-\frac{2}{p}\right\},\qquad
 \Delta_X(\varepsilon)\leq\varepsilon^\alpha,
 \qquad 0<\varepsilon<1.
\]
Corollary~\ref{cor:delta-sphere-embedding} therefore gives an embedding
of $S_X$ into $S_{\ell_2}$ with exponents $1/(2-\eta)$ and $\eta$ for
every $0<\eta<\alpha$, which are worse than those obtained
using \eqref{eq:mazur-midpoint-estimate}.

\begin{remark}
Let $X$ be the interpolation space at $\theta$ of a family as in
Definition~\ref{defIntInf}. Suppose that there is a uniformly convex
space $Y\in\mathcal X$ such that $X_w=Y$ for almost every $w$ in a
measurable set $A\subseteq\partial\mathbb S$ with $\mu_\theta(A)>0$.
Then for every $1<q<\infty$, the argument in the proof of Proposition~\ref{prop:ferenczi-boundary-embedding}
gives a uniform embedding
$S_X\to S_{L_q(A,\nu;Y)}$, where $\nu=\frac{\mu_\theta|_A}{\mu_\theta(A)}$.
\end{remark}

\appendix
\section{Construction of a strongly compatible family}
\label{app:strong-compatibility}

Since the definition of arcwise $\theta$-Euclidean spaces assumes only
compatibility of the family, and we would like to apply our existence
and reiteration results (which require strong compatibility) to these
spaces, in this appendix we prove the following technical result.
Beginning with a merely compatible family, we construct a strongly
compatible one whose interpolation spaces are linearly isometric to
those of the original family at every interior point, and we also have the
property that its boundary spaces are equal to $\ell_2^n$ wherever we had
Hilbertian spaces, up to a set of measure zero.

An \emph{ellipsoid} in $\mathbb{R}^d$ is a set of the form
\[
    E=\{x\in\mathbb{R}^d:(x-a)^TQ(x-a)\leq1\},
\]
where $a\in\mathbb{R}^d$ and $Q$ is a real symmetric positive
definite matrix.

We will use the following consequence of John's ellipsoid theorem.

\begin{theorem}\label{thm:loewner-ellipsoid}
    Let $d\geq1$, and let $B\subset\mathbb{R}^d$ be a compact
    convex set with nonempty interior, symmetric about the origin:
    $B=-B$. There is a unique ellipsoid $E$ of minimum volume
    containing $B$. This ellipsoid is centered at the origin and satisfies
    \[
        d^{-1/2}E\subseteq B\subseteq E.
    \]
\end{theorem}
\begin{proof}
    See \cite[Theorem~3.1 and pp.~16,~19]{Ball1997} for John's theorem,
    the bound in the symmetric case, and the deduction of the
    containing-ellipsoid result by duality.
\end{proof}

We denote by $N^+(\mathbb{D})$ the \emph{Smirnov class}
\[
    N^+(\mathbb{D})
    =\left\{\frac{g}{h}:g,h\in H^\infty(\mathbb{D}),\ h\text{ outer}\right\};
\]
see \cite[Definition~2.18(ii)]{GarciaRoss2013}.
This is the same class that Pisier defines by conditions on the
integrals of $\log^+|f|$ in \cite[p.~24]{Pisier08} (see
\cite[Section~2.5, Theorem~2.10]{Duren1970} for the equivalence).
Notice that $N^+(\mathbb{D})$ is closed under multiplication and addition,
and write $N^+(\mathbb{D};\mathbb{C}^n)$ for the functions whose
coordinates belong to $N^+(\mathbb{D})$.

The proof of the following proposition combines Lemma~5.1 of
Pisier \cite{Pisier08} with Theorem~\ref{thm:loewner-ellipsoid}.
A related construction appears in Rochberg
\cite[Theorem~3.1(e)]{Rochberg1984}, where he uses inscribed ellipsoids as the
unit balls of a family of Hilbert spaces to study how the volume of the largest
inscribed ellipsoid varies with the interpolation point. Here we
use ellipsoids containing the unit balls of the boundary spaces and send them to the
Euclidean ball by an analytic change of coordinates to obtain strong
compatibility.

\begin{proposition}\label{prop:strong-normalization}
    For any compatible family $(X_w)_{w\in\partial\mathbb D}$,
    there exists a strongly compatible
    family $(Y_w)_{w\in\partial\mathbb D}$ such that, for almost
    every $w$,
    \[
        |y|_2\leq\|y\|_{Y_w}\leq\sqrt{2n}\,|y|_2,
        \qquad y\in\mathbb{C}^n,
    \]
    and $Y_w=\ell_2^n$ whenever $X_w$ is Hilbertian. Moreover,
    the corresponding interpolation spaces $X_z$ and $Y_z$
    are linearly isometric for every $z\in\mathbb{D}$.
\end{proposition}

\begin{proof}
    \textit{Step 1. Construction of the norms $q_w$.}

    Write $p_w(x)=\|x\|_w$. By compatibility, there are measurable
    functions $c,C>0$, with $\log c,\log C\in L_1(m)$, such that
    \begin{equation}\label{eq:normalization-original-comparison}
        c(w)|x|_2\leq p_w(x)\leq C(w)|x|_2
    \end{equation}
    for every $x\in\mathbb{C}^n$ and almost every $w$.

    Identify $\mathbb{C}^n$ with $\mathbb{R}^{2n}$ and let
    $B_w=\{x:p_w(x)\leq1\}$.
    By Theorem~\ref{thm:loewner-ellipsoid}, there is a unique
    ellipsoid $E_w$ of minimum volume containing $B_w$; it is
    centered at zero and satisfies
    \begin{equation}\label{eq:normalization-ellipsoid-inclusions}
        (2n)^{-1/2}E_w\subseteq B_w\subseteq E_w.
    \end{equation}

    Write $E_w=\{x\in\mathbb{R}^{2n}:x^TQ_wx\leq1\}$, where
    $Q_w$ is real symmetric positive definite, and set
    $q_w(x)=\sqrt{x^TQ_wx}$. From \eqref{eq:normalization-ellipsoid-inclusions}
    it follows that
    \begin{equation}\label{eq:normalization-ellipsoid-comparison}
        q_w(x)\leq p_w(x)\leq\sqrt{2n}\,q_w(x).
    \end{equation}

    We next check that $q_w$ is a complex Hilbert norm on
    $\mathbb{C}^n$. Since $e^{it}B_w=B_w$ for every
    $t\in\mathbb{R}$, we have that $e^{it}E_w$ is another ellipsoid
    containing $B_w$, with the same volume as $E_w$.
    Uniqueness of the minimum-volume ellipsoid gives
    $e^{it}E_w=E_w$, and therefore $q_w(e^{it}x)=q_w(x)$.

    For $\lambda=re^{it}\in\mathbb C$, with $r\geq0$, we have
    \[
        q_w(\lambda x)=r\,q_w(e^{it}x)=|\lambda|q_w(x).
    \]
    Thus $q_w$ is a complex norm. Since it satisfies the parallelogram
    identity, $q_w$ is a complex Hilbert norm.

    If $X_w$ is Hilbertian, then $B_w$ is itself an ellipsoid, so
    $E_w=B_w$ and $q_w=p_w$.

    \textit{Step 2. Compatibility of the family $(\mathbb C^n,q_w)$.}

    We shall check that the family
    $\bigl((\mathbb C^n,q_w)\bigr)_{w\in\partial\mathbb D}$ is compatible. We begin by proving that
    $w\mapsto q_w(x)$ is measurable for every fixed
    $x\in\mathbb{C}^n$. Let
    $S=\{x\in\mathbb{C}^n:|x|_2=1\}$.
    Regard the restrictions of the norms to $S$ as continuous
    real-valued functions, equipped with the uniform norm. For fixed
    $x\in S$, consider the composition
    \[
        w\longmapsto p_w|_S\longmapsto q_w|_S\longmapsto q_w(x).
    \]
    The first map is measurable because $S$ is a compact metric
    space and $w\mapsto p_w(u)$ is measurable for every $u\in S$.
    The last map is evaluation at $x$, which is continuous in the
    uniform norm. It remains to prove that the middle map is continuous.

    For this, suppose norms $p_k$ converge uniformly on $S$ to a
    norm $p$. Let $B_k,B$ be their unit balls, and let $E_k,E$
    be the corresponding minimum-volume containing ellipsoids. Write
    \[
        \begin{aligned}
            E_k&=\{x:x^TQ_kx\leq1\},
            &\qquad q_k(x)&=\sqrt{x^TQ_kx},\\
            E&=\{x:x^TQx\leq1\},
            &\qquad q(x)&=\sqrt{x^TQx}.
        \end{aligned}
    \]
    On the compact sphere $S$, the norm $p$ has a positive minimum
    and a finite maximum. Uniform convergence therefore gives
    $a,b>0$ such that $a\leq p_k(u)\leq b$ for every $u\in S$
    and all sufficiently large $k$. Writing $x=|x|_2u$ gives
    \[
        a|x|_2\leq p_k(x)\leq b|x|_2
        \qquad(x\in\mathbb{C}^n).
    \]
    Applying \eqref{eq:normalization-ellipsoid-comparison} to
    $p_k,q_k$ gives $p_k/\sqrt{2n}\leq q_k\leq p_k$, and hence
    \[
        \frac{a^2}{2n}|x|_2^2
        \leq x^TQ_kx\leq b^2|x|_2^2.
    \]
    Thus every eigenvalue of $Q_k$ lies in the fixed interval
    $[a^2/(2n),b^2]$. The matrices $Q_k$ therefore form a bounded
    sequence in the finite-dimensional space of real symmetric
    matrices, so they have convergent subsequences.

    Choose any such subsequence $Q_{k_j}\to Q'$. The same bounds
    hold for $Q'$, so it is positive definite and defines an ellipsoid
    \[
        E'=\{x:x^TQ'x\leq1\}.
    \]
    Since $q_{k_j}(x)\leq p_{k_j}(x)$, passing to the limit gives
    $\sqrt{x^TQ'x}\leq p(x)$. In particular, $B\subseteq E'$.
    For every $\varepsilon>0$, for all sufficiently large $k$,
    \[
        B_k\subseteq(1+\varepsilon)B\subseteq(1+\varepsilon)E,
    \]
    and minimality gives
    \[
        \operatorname{vol}(E_k)
        \leq(1+\varepsilon)^{2n}\operatorname{vol}(E).
    \]
    Passing to the subsequential limit and then letting
    $\varepsilon\to0^+$ gives
    $\operatorname{vol}(E')\leq\operatorname{vol}(E)$.
    Minimality and uniqueness therefore imply $E'=E$. Every
    convergent subsequence of $(Q_k)$ consequently has the same
    limit $Q$. Since $(Q_k)$ is bounded,
    $Q_k\to Q$. Thus $q_k$ converges uniformly to $q$ on $S$, proving
    the continuity of the middle map. The composition above is
    therefore measurable for every $x\in S$. 
    Now, for an arbitrary
    nonzero $x\in\mathbb{C}^n$, the identity
    \[
        q_w(x)=|x|_2\,q_w\!\left(\frac{x}{|x|_2}\right)
    \]
    shows that $w\mapsto q_w(x)$ is measurable for every $x\neq0$.
    For $x=0$, this map is identically zero and therefore measurable.

    Moreover, \eqref{eq:normalization-ellipsoid-comparison} and
    \eqref{eq:normalization-original-comparison} give
    \[
        \frac{c(w)}{\sqrt{2n}}|x|_2
        \leq q_w(x)\leq C(w)|x|_2.
    \]
    The logarithms of these comparison functions are integrable, so
    $\bigl((\mathbb C^n,q_w)\bigr)_{w\in\partial\mathbb D}$ is compatible.

    \textit{Step 3. Construction of the family $(Y_w)$.}

    Since every member of
    $\bigl((\mathbb C^n,q_w)\bigr)_{w\in\partial\mathbb D}$ is Hilbertian,
    Pisier's Lemma~5.1,
    together with the definition of equivalence in
    \cite[Section~5.6]{Pisier08}, provides an analytic map
    $T:\mathbb{D}\longrightarrow\mathrm{GL}_n(\mathbb{C})$,
    with the entries of $T$ and $T^{-1}$ in $N^+(\mathbb{D})$,
    that transforms the boundary norms $q_w$ into the Euclidean norm.

    Taking nontangential limits in $T T^{-1}=I$ shows that
    $T_\partial(w)$ is invertible and
    $(T^{-1})_\partial(w)=T_\partial(w)^{-1}$ almost everywhere. The boundary isometry supplied by Pisier's lemma can therefore be
    written as
    \[
        q_w\bigl(T_\partial(w)^{-1}y\bigr)=|y|_2,
        \qquad y\in\mathbb{C}^n,
    \]
    outside a single null set.

    Define
    \[
        \|y\|_{Y_w}=p_w\bigl(T_\partial(w)^{-1}y\bigr)
    \]
    outside that null set, and assign the Euclidean norm on it. The map
    $(w,x)\mapsto p_w(x)$ is jointly measurable because it is
    measurable in $w$ and continuous in $x$. Since
    $w\mapsto T_\partial(w)^{-1}$ is also measurable, the family
    $(Y_w)_{w\in\partial\mathbb D}$ is measurable. Applying
    \eqref{eq:normalization-ellipsoid-comparison} to
    $T_\partial(w)^{-1}y$ gives
    \[
        |y|_2\leq\|y\|_{Y_w}\leq\sqrt{2n}\,|y|_2.
    \]
    Thus $(Y_w)_{w\in\partial\mathbb D}$ is strongly compatible. Whenever $X_w$ is
    Hilbertian, outside the exceptional null set, $p_w=q_w$, and hence
    $\|y\|_{Y_w}=|y|_2$.

    \textit{Step 4. The spaces $X_z$ and $Y_z$ are linearly isometric.}

    It remains to prove the equality of interpolation norms. Fix
$z\in\mathbb D$. By Lemma~\ref{lem:strip-hardy-correspondence},
    Theorem~\ref{interpolationFamilies} with $p=1$ gives
    \[
        \|x\|_{X_z}
        =\inf_{\substack{f\in H^1(\mathbb{D};\mathbb{C}^n)\\ f(z)=x}}
        \int_{\partial\mathbb{D}}
            p_w(f_\partial(w))\,d\mu_z^{\mathbb{D}}(w).
    \]

    Multiplication by $T$ and $T^{-1}$ preserves
    $N^+(\mathbb{D};\mathbb{C}^n)$. We first show that the preceding
    $H^1$ infimum agrees with the norm defined by Pisier's formula
    \cite[(5.3)]{Pisier08}, which,
    after a disk automorphism taking $0$ to $z$, reads
    \[
        P_z(x):=
        \inf_{\substack{f\in N^+(\mathbb{D};\mathbb{C}^n)\\ f(z)=x}}
        \operatorname*{ess\,sup}_{w\in\partial\mathbb{D}}
            p_w(f_\partial(w)).
    \]
    Indeed, \cite[Section~5.2]{Pisier08} and Jensen's inequality give
    $P_z(x)\leq\|x\|_{X_z}$. Conversely, let
    $f\in N^+(\mathbb{D};\mathbb{C}^n)$ satisfy $f(z)=x$ and
    \[
        M:=\operatorname*{ess\,sup}_{w\in\partial\mathbb{D}}
            p_w(f_\partial(w))<\infty.
    \]
    For every $\varepsilon>0$,
    \cite[Proposition~2.5]{CCRSW_infinite} provides a bounded analytic
    function $g\colon\mathbb{D}\to\mathbb{C}^n$ such that
    \[
        g(z)=x,
        \qquad
        \operatorname*{ess\,sup}_{w\in\partial\mathbb{D}}
            p_w(g_\partial(w))\leq(1+\varepsilon)M.
    \]
    Since $g\in H^1(\mathbb{D};\mathbb{C}^n)$, the preceding
    $H^1$ formula gives
    \[
        \|x\|_{X_z}
        \leq\int_{\partial\mathbb{D}}
            p_w(g_\partial(w))\,d\mu_z^{\mathbb{D}}(w)
        \leq(1+\varepsilon)M.
    \]
    Letting $\varepsilon\to0^+$ and taking the infimum over
    $f$ gives $\|x\|_{X_z}\leq P_z(x)$, proving equality.

    The same identity holds for the family $(Y_w)_{w\in\partial\mathbb D}$.

    The change of variables $g=Tf$, with inverse $f=T^{-1}g$,
    defines a bijection from the functions in
    $N^+(\mathbb{D};\mathbb{C}^n)$ satisfying $f(z)=x$ to those
    satisfying $g(z)=T(z)x$. Moreover,
    \[
        \|(Tf)_\partial(w)\|_{Y_w}
        =p_w\bigl(T_\partial(w)^{-1}T_\partial(w)f_\partial(w)\bigr)
        =p_w(f_\partial(w))
    \]
    almost everywhere.
    Thus the corresponding functions have equal boundary essential
    suprema. Taking infima for the two families gives
    \[
        \|T(z)x\|_{Y_z}=\|x\|_{X_z}.
    \]
    Since $T(z)$ is invertible, it is a surjective
    isometry from $X_z$ to $Y_z$.

\end{proof}

\begingroup
\renewcommand*{\addtocontents}[2]{}
\section*{AI/LLM disclosure}

The authors engaged in extensive discussions with OpenAI's GPT-6, which
assisted in adapting the arguments concerning minimal functions and
reiteration in Lemmas~\ref{lem:existence-minimal-functions},
\ref{lem:coherence}, and~\ref{lem:restriction-reiteration}, and in
Proposition~\ref{OptimalFamily}.
The model also suggested the approaches used in
Proposition~\ref{prop:strong-normalization}
and Theorem~\ref{thm:subquotient-short-route}.
The idea of extending the boundary family to $\mathbb S^{(2)}$
by setting $X_{2+it}=\overline{X_{it}}^{\,*}$ came from the authors.
In an earlier version of Theorem~\ref{thm:harnack-sphere-homeomorphisms}, the authors obtained
continuity bounds of order $t^{\frac{1}{3}}|\log t|$ for the Daher map and
$t^{\frac{\theta}{2+\theta}}|\log t|$ for its inverse. Starting from these estimates
and an earlier version of Theorem~\ref{thm:comparison}, the model suggested
the argument using Harnack's inequality that yields the present H\"older exponents $\frac{1}{2-\theta}$ and
$\theta$, without logarithmic factors.
The authors independently verified all mathematical arguments
and take full responsibility for the content of the paper.

\endgroup

\end{document}